\PassOptionsToPackage{table,dvipsnames}{xcolor}
\documentclass[onefignum,onetabnum]{siamart251216}

\usepackage[english]{babel}

\usepackage{amssymb,amsfonts}
\usepackage{tikz}
\usepackage{pgfplots}
\pgfplotsset{compat=1.18}
\newcommand{\kappacolorbar}[4][0.5\linewidth]{%
    \begin{tikzpicture}
        \begin{axis}[
            hide axis, scale only axis, width=0pt, height=0pt,
            colormap/viridis,
            point meta min=#2, point meta max=#3,
            colorbar horizontal,
            colorbar style={
                width=#1, height=0.25cm,
                axis line style={draw=none},
                xtick={#4},
                xtick pos=left, tick align=outside, major tick length=3pt,
                tick style={black, very thin},
                xticklabel style={font=\footnotesize,
                    /pgf/number format/fixed,
                    /pgf/number format/fixed zerofill,
                    /pgf/number format/precision=1},
                xlabel={\(\kappa\)},
            },
        ]
            \addplot[draw=none] coordinates {(0,0)};
        \end{axis}
    \end{tikzpicture}%
}
\usepackage{subcaption}
\usepackage{algpseudocode}

\usepackage{mathsemantics}

\headers{CutFEM for fourth-order geometric curvature flows}{N. Berre, E. Neiva, and A. Massing}

\title{A cut finite element method for fourth-order geometric curvature flows\thanks{Submitted to the editors December 23, 2026.
\funding{E.N.~gratefully acknowledges support from the Ram\'on y Cajal programme funded by the Spanish Ministry of Science, Innovation and Universities (grant agreement No.~RYC2024-050687-I).}}}

\author{Nanna Berre\thanks{Department of Mathematical Sciences, Norwegian University of Science and
Technology, Trondheim, Norway (\email{nanna.berre@ntnu.no}, \email{andre.massing@ntnu.no}).
Corresponding author: Nanna Berre.}
\and Eric Neiva\thanks{Departament de Mec\`anica de Fluids (MF), Escola d'Enginyeria Barcelona Est,
Universitat Polit\`ecnica de Catalunya \(\cdot\) BarcelonaTech (UPC), 08019 Barcelona, Spain
(\email{eric.neiva@upc.edu}).}
\and Andr\'e Massing\footnotemark[2]}

\ifpdf
\hypersetup{
  pdftitle={A cut finite element method for fourth-order geometric curvature flows},
  pdfauthor={Nanna Berre, Eric Neiva, and Andr\'e Massing}
}
\fi

\newcommand{\gradG}{\nabla_\Gamma}
\newcommand{\laplaceG}{\Delta_\Gamma}
\newcommand{\cpG}{\boldsymbol{\mathrm{cp}}}

\begin{document}
\maketitle

\begin{abstract}
We present a cut finite element method for fourth-order geometric flows of closed surfaces, namely
surface diffusion and Willmore flow with and without spontaneous curvature.
The surface is the zero level set of a finite element function and cuts a fixed background mesh
arbitrarily. We discretize an evolution equation for the scalar mean curvature, which is
computed together with the normal velocity from one linear system per time step.
Continuous finite elements suffice, and no surface mesh is needed. A
normal-gradient stabilization controls the discrete functions independently of the cut position and
extends the curvature to a neighborhood of the moving surface.
For a circle under Willmore flow, we observe first-order convergence of the radius and the curvature.
In three dimensions, ellipsoids relax to spheres, a perturbed torus approaches the Clifford torus, and
capsules form pearls under Willmore flow with spontaneous curvature.
Under surface diffusion, we follow a rod through its pinch-off until the two parts become spheres. 
\end{abstract}

\begin{keywords}
geometric flows, surface diffusion, Willmore flow, spontaneous curvature, cut finite element method, topological change
\end{keywords}

\begin{MSCcodes}
65M60, 65M85, 53E40, 35R37
\end{MSCcodes}

\section{Introduction}
Let \(\Gamma(t) \subset \mathbb{R}^d\), \(d \in \{2,3\}\), be a closed hypersurface with outward unit
normal~\(\bn\).
In this paper, we compute its
evolution under two fourth-order geometric flows, which prescribe the normal velocity \(V_\bn\) as
\begin{subequations}
\label{eq:intro-flows}
\begin{alignat}{2}
    \label{eq:surface-diffusion}
    V_\bn &= -\laplaceG \kappa
    & \qquad & \text{(Surface diffusion)}, \\
    \label{eq:willmore-flow}
    V_\bn &= -\laplaceG \kappa - (\kappa-\kappa_0)\, |\gradG \bn|^2
        + \tfrac12 \kappa\, (\kappa-\kappa_0)^2
    & & \text{(Willmore flow)},
\end{alignat}
\end{subequations}
where \(\gradG\) and 
\(\laplaceG\) refer to
the surface gradient and Laplace--Beltrami operator, respectively,
and \(\kappa = 
- \operatorname{tr} (\gradG \bn)=
-\gradG \cdot \bn
 \)
is the mean curvature computed as the trace of the
Weingarten map \(\gradG \bn\) with 
Frobenius norm \(|\gradG \bn|\),
and \(\kappa_0 \in \mathbb{R}\) is a constant spontaneous curvature.
The first evolution law is known as
surface diffusion and is the \(H^{-1}\)-gradient flow of the surface area. The second law is the
\(L^2\)-gradient flow of the Helfrich energy
\(\frac12 \int_{\Gamma} (\kappa-\kappa_0)^2 \, dS\)~\cite{Helfrich1973}, and classical
Willmore flow corresponds to the special case \(\kappa_0 = 0\). For \(\kappa_0 \neq 0\), we call~\cref{eq:willmore-flow}
Willmore flow with spontaneous curvature.\footnote{
The name Helfrich flow is often reserved for the variant
that also preserves area and volume~\cite{BarrettGarckeNurnberg2008a,Zhao2026}, which we do not
consider here.}

Both flows have a physical origin. Mullins introduced surface diffusion to model thermal
grooving~\cite{Mullins1957}. It describes how atoms move along the surface of a solid, for instance in
epitaxial growth and solid-state dewetting~\cite{BaoZhao2021}.
Canham~\cite{Canham1970} used a bending energy to explain the shape of red blood cells, and
Helfrich~\cite{Helfrich1973} added the spontaneous curvature to account for asymmetric leaflets in lipid bilayers of cell membranes.
Thus, Willmore flow has become a standard model in biophysics for
studying the continuum mechanical equilibrium and relaxation dynamics of cell
shapes~\cite{TuOu-Yang2014,Deserno2015,Noguchi2025a,BassereauJinBaumgartEtAl2018,BarrettGarckeNurnberg2020}.
Computing fourth-order geometric flows is challenging for several reasons.
First, the normal velocity contains the surface Laplacian of the mean curvature,
that is, fourth-order derivatives of the surface position. A direct discretization
would therefore require a \(C^1\)-continuous surface representation.
Second, the equations are highly nonlinear and posed on a surface that is itself
unknown. Since the flows prescribe only the normal velocity, a discretization must
also decide how its representation of the surface moves tangentially.
Third, fourth-order flows lack a maximum principle. Surfaces can undergo large
deformations, self-intersect, or change topology in finite time, for instance
through a pinch-off under surface diffusion, where the curvature blows
up~\cite{BanschMorinNochetto2005}.
The approaches reviewed below differ mainly in how they address these issues.

Arguably, the most common discretization approach for geometric flows
is the parametric finite element method, 
where the triangulated surface moves along 
with the flow~\cite{BarrettGarckeNurnberg2020}.
It was first introduced in~\cite{Dziuk1990}
to solve the second-order mean curvature flow.
Later, with the curvature as an additional unknown, $C^0$-conforming
mixed finite element formulations have been devised to handle fourth-order
flows including surface diffusion~\cite{BanschMorinNochetto2005},
Willmore flow~\cite{Dziuk2008}, and
biomembranes~\cite{BonitoNochettoPauletti2010JCP}.
In contrast, isogeometric methods represent the surface by smooth splines, which can be used for
fourth-order operators directly~\cite{BartezzaghiDedeQuarteroni2019}.

Since the flows only prescribe the normal velocity, the surface mesh may degenerate, 
requiring either mesh regularization~\cite{BanschMorinNochetto2005,MaKlug2008}
or remeshing~\cite{RemacleGeuzaineCompereEtAl2010}.
Alternatively, a large class of methods pioneered by Barrett, Garcke,
and
N\"urnberg~\cite{BarrettGarckeNurnberg2007a,BarrettGarckeNurnberg2008,BarrettGarckeNurnberg2008a,BarrettGarckeNurnberg2016Willmore}
incorporates a suitable tangential motion obtained from a weak form of
the curvature to improve the mesh quality of the evolving surface.
The idea was further developed in~\cite{HuLi2022,BaiHuLi2024,DuanLi2024,GaoLi2025},
where artificial tangential motions are constructed such that either the deformation or
its rate is minimized subject to an $H^1$-energy functional and normal
velocity constraints.
In addition,
structure-preserving methods,
which inherit the decay of the energy,
the conservation of volume, or both,
have received much attention in recent years~\cite{BaoZhao2021,Duan2025,GaoGarckeLiEtAl2026,GaoLiTang2026a,GarckeLiNurnbergEtAl2026,ZhangAndrewsFarrell2026,Zhao2026}.

A further idea is to discretize an evolution equation for the mean curvature itself.
Supplemented with a discrete evolution equation for the normal vector, this approach led to the first
convergence proofs for parametric finite element methods, for mean curvature
flow~\cite{KovacsLiLubich2019} and then for Willmore flow and surface
diffusion~\cite{KovacsLiLubich2021}.
More recently, the evolution equation for the mean curvature alone, combined with a separate
equation for the tangential velocity, has led to energy-stable schemes for Willmore
flow~\cite{GarckeNurnbergZhao2026}.

All these methods represent the surface by a mesh with fixed connectivity, so a topological change
has to be detected and carried out by surgery, see e.g.~\cite{Kovacs2024}.
Implicit methods avoid surgery by describing the surface through a function on a fixed background
mesh. Level set methods~\cite{SayeSethian2020} keep the surface sharp. Finite element formulations
for Willmore flow~\cite{DroskeRumpf2004,BurgerStockerVoigt2008} and surface
diffusion~\cite{BurgerStockerVoigt2008} evolve all level sets at once, with an extended mean
curvature computed in the bulk, and need frequent redistancing to compensate for the missing maximum
principle.
Diffuse interface methods~\cite{DuFeng2020} replace the surface by a thin layer, which the mesh has to
resolve. They recover the bending energy in the sharp-interface limit~\cite{DuLiuRyhamEtAl2005}, but
the phase-field equation for Willmore flow is again of fourth order, which has been addressed with
smooth splines~\cite{ValizadehRabczuk2019}.

Trace and cut finite element methods (TraceFEM, CutFEM) combine a sharp implicit surface with partial differential equations that are posed on the surface itself. 
They use the finite element functions of a background
mesh that the surface cuts
arbitrarily~\cite{OlshanskiiReuskenGrande2009,BurmanClausHansboEtAl2014,BurmanHansboLarsonEtAl2025},
and suitable stabilization makes them stable, optimally convergent, and
well conditioned for every cut
position~\cite{BurmanHansboLarsonEtAl2016c,BurmanHansboLarson2018,GrandeLehrenfeldReusken2018,BurmanHansboLarsonEtAl2020a,LarsonZahedi2020}.
However, most of this work concerns partial differential equations on surfaces
that are stationary or follow a prescribed motion~\cite{LehrenfeldOlshanskiiXu2018,OlshanskiiReuskenSchwering2023}.
For geometric curvature flows, their potential is completely underexplored,
with the notable exception of~\cite{CenanovicHansboLarson2015}
where the stabilized mean curvature vector from~\cite{HansboLarsonZahedi2015b} was used to compute
minimal surfaces via mean curvature flow.
For fourth-order geometric flows, we are not aware of any such method,
and the goal of this paper is to close this gap. Our main contributions are the following:

\begin{itemize}
    \setlength{\itemsep}{0pt}\setlength{\parskip}{0pt}
    \item We develop the first level-set-based CutFEM for surface diffusion and for
Willmore flow with and without spontaneous curvature.
    \item All flows are treated in the same way:
    the normal velocity law is combined with CutFEM-amenable evolution equations for the mean curvature and the level set function.
    Neither a surface mesh nor a tangential motion is needed.
    \item A normal-gradient stabilization for the normal velocity and the curvature serves two purposes. It controls the discrete
    functions independently of how the surface cuts the mesh, and it extends the 
    quantities to a band that contains the surface at the next time step.
    \item Each time step requires only the solution of linear systems for unknowns discretized by
    continuous elements on the background mesh.
    \item We compute through a pinch-off for surface diffusion. The level set function handles the change of topology seamlessly, but the
    curvature evolution equation does not hold there. We therefore reset the curvature from the stabilized mean curvature vector until the new tips are resolved.
    \item The proposed method shows excellent performance:
    We obtain first-order convergence in two dimensions for simultaneous mesh and time step refinements,
    while our three-dimensional experiments agree closely with previous studies using
    parametric methods~\cite{ContriFrancisMassingEtAl2026,BaoGarckeNurnberg2022}.
    In all experiments, the energy of the numerical solution decreases monotonically.
\end{itemize}
The remainder of the manuscript is organized as follows.
\Cref{sec:fourth-order-geometric-flows} 
recalls how to compute important geometric quantities
from the surface level sets and introduces the flows and their weak formulation.
Our proposed cut finite element method is detailed 
in~\cref{sec:numerics}, including 
accurate recovery operations for the Weingarten map and mean curvature vector,
and the use of stabilizations
to extend surface quantities to a narrow bulk mesh band
to facilitate time stepping and level set advection.
Afterwards in~\cref{sec:experiments}, we present numerical evidence of
the performance of our method using well-established benchmarks for
surface diffusion and Willmore flow, including pearling and pinch-off
examples. \Cref{sec:conclusions} concludes the paper with discussion and future work.

\section{Fourth-order geometric flows}
\label{sec:fourth-order-geometric-flows}
In this section, we introduce the continuous setting on which our
method is built.  We first recall the level set representation of the
evolving surface and the surface differential operators we need, and
then summarize the gradient flow structure of the two flows
in~\cref{eq:intro-flows}, before we present a mixed weak formulation
in which the mean curvature and the normal velocity are the unknowns.

\subsection{Level set representation}
\label{ssec:level-set-representation}
In this work, we consider fourth-order geometric flows of a smooth
closed, embedded hypersurface \(\Gamma(t) \subset \mathbb{R}^d\), \(d
\in \{2,3\}\), inside a fixed bounded domain \(\Omega \subset
\mathbb{R}^d\). 
Such a hypersurface is the boundary of a bounded open
set \(\Omega_1(t) \subset \Omega\) with complement \(\Omega_2(t) = \Omega \setminus \overline{\Omega_1(t)}\), and we write \(\bn\) for the
unit normal of \(\Gamma(t)\) pointing out of \(\Omega_1(t)\).
To facilitate large deformations and topological changes in our method,
we choose to represent the hypersurface by a level set function \(\phi(\cdot, t) \colon \Omega \to \mathbb{R}\) such that
\begin{align}
    \Gamma(t) = \{ \phi(\cdot, t) = 0 \}, \qquad
    \Omega_1(t) = \{ \phi(\cdot, t) < 0 \}.
\end{align}
As usual, we assume that $0$ is a regular value of $\phi$. It is
then known~\cite[Ch.~14.6]{GilbargTrudinger2001} that there is a
tubular neighborhood \(U_\delta(\Gamma) = \{ \bx \in \Omega :
\operatorname{dist}(\bx, \Gamma) < \delta \}\) for  \(\delta > 0\)
small enough, such that for every \(\bx \in U_\delta(\Gamma)\), 
\(\nabla\phi \neq \bnull  \) and there exists a unique closest point \(\cpG_\Gamma(\bx) \in \Gamma\) characterized by
\begin{align}
   \bx = \cpG_\Gamma(\bx) + d_\Gamma(\bx) \bn(\cpG_\Gamma(\bx)).
\end{align}
Here, \(d_\Gamma(\bx)\) denotes the signed distance function of \(\Gamma\) given by
\begin{align}
    d_\Gamma(\bx) = \begin{cases}
        \operatorname{dist}(\bx, \Gamma), & \bx \in \Omega_2(t),\\
        -\operatorname{dist}(\bx, \Gamma), & \bx \in \Omega_1(t).
    \end{cases}
\end{align}
A function \(v\) on \(\Gamma\) can then be extended
to the tubular neighborhood \(U_\delta(\Gamma)\) by defining the extension as
\begin{align}
    \label{eq:extension}
    v^e(\bx) = v(\cpG_\Gamma(\bx)),
\end{align}
which as a result is constant in the normal direction. 
Note that for a smooth level set function \(\phi\), the normal \(\bn\)  
possesses a natural extension to the tubular neighborhood \(U_\delta(\Gamma)\) by \(\bn(\bx) = \nabla\phi(\bx) / |\nabla\phi(\bx)|\), and in the particular case of 
$\phi = d_\Gamma$, it holds that \( \nabla \phi(\bx) = \bn^e(\bx)\)
and thus \(|\nabla\phi| = 1\) in \(U_\delta(\Gamma)\).
Given a normal field $\bn(\bx)$ in $U_\delta(\Gamma)$, we define the tangential projection \(\bP(\bx) = \bI - \bn(\bx) \otimes \bn(\bx)\), which projects vectors onto the hyperplane that is 
tangent to the hypersurface $\phi^{-1}(\phi(\bx))$ at $\bx$. 

Next, we recall the definitions of relevant surface differential operators and curvature quantities.
For a scalar function \(v\) and a vector field \(\bv\)
defined in a neighborhood of \(\Gamma\), their respective (extended)
surface gradients are given by \(\gradG v = \bP \nabla v\) and
\(\gradG \bv = (\nabla \bv) \bP\). Moreover, we introduce the
surface divergence \(\gradG \cdot \bv = \operatorname{tr}(\gradG \bv)\)
and the Laplace--Beltrami operator given by
\(\laplaceG v = \gradG \cdot \gradG v\).
The curvature on regular level sets is encoded in the Weingarten map \(\gradG \bn\), 
and its Frobenius norm is defined by \(|\gradG \bn|^2 = \operatorname{tr}((\gradG \bn)^{\top} (\gradG \bn))\). 
Then the mean (or rather total) curvature is simply given as the negative trace of the Weingarten map, i.e., \(\kappa = -\operatorname{tr}(\gradG \bn)\).
Note that the Weingarten map and the mean curvature can be computed from the Hessian of \(\phi\),
\begin{align}
    \label{eq:weingarten-level-set}
    \gradG \bn = \frac{1}{|\nabla\phi|}\, \bP \,(\nabla\nabla\phi)\, \bP, \qquad
    \kappa = -\operatorname{tr}(\gradG \bn) = -\gradG \cdot \bn,
\end{align}
where the projection from the left is redundant only if \(|\nabla\phi|\) is constant along \(\Gamma\).
Also, with the employed definition \(\kappa\) corresponds to the sum
of the principal curvatures and satisfies \(\kappa < 0\) for convex
\(\Omega_1\).

\subsection{Gradient flow structure}
\label{sec:gradient-flow-structure}
Let \(V_\bn\) denote the normal velocity of the surface \(\Gamma(t)\) in the direction of \(\bn\).
The level set function representing the surface then satisfies
\begin{align}
    \label{eq:level-set-transport}
    \partial_t \phi + V_\bn\, \bn \cdot \nabla\phi = 0
    \qquad \text{on } \Gamma(t).
\end{align}
The normal velocity \(V_\bn\) is prescribed by one of the two flows in~\cref{eq:intro-flows},
and both are gradient flows, but of different energies and with respect to different metrics:
Willmore flow~\cref{eq:willmore-flow}
is the \(L^2\)-gradient flow of the Helfrich energy, which decreases along the flow,
\begin{align}
    \label{eq:helfrich-energy}
    E = \frac{1}{2} \int_{\Gamma(t)} (\kappa-\kappa_0)^2 \, dS,
    \qquad
    \frac{d}{dt} E = -\int_{\Gamma(t)} V_\bn^2 \, dS \leqslant 0.
\end{align}
Surface diffusion~\cref{eq:surface-diffusion} on the other hand
corresponds to the \(H^{-1}\)-gradient flow of the area, which 
conserves the enclosed volume and decreases the area,
\begin{align}
    E = |\Gamma(t)|, \qquad
    \frac{d}{dt}|\Omega_1(t)| = \int_{\Gamma(t)} V_\bn \, dS = 0,
    \quad
    \frac{d}{dt}|\Gamma(t)| = -\int_{\Gamma(t)} |\gradG \kappa|^2 \, dS \leqslant 0.
\end{align}
We will monitor these quantities in our numerical experiments presented in \cref{sec:experiments}.

\subsection{Curvature evolution and weak formulation}
\label{ssec:weak-formulation}

Both flows will be discretized in mixed form, with \(\kappa\) as an independent unknown.
Here, we exploit the fact that, for a surface moving with velocity \(V_\bn\), the 
evolution of the mean curvature is governed by the equation
\begin{align}
   \label{eq:curvature-evolution}
   {\partial_t^{\circ} \kappa}  =  \laplaceG V_\bn + V_\bn |\gradG \bn|^2
        \quad \text{on } \Gamma(t),
\end{align}
where \(\partial_t^{\circ}\) refers to the normal time derivative, in the notation of~\cite{DziukElliott2013}. 
Note that if \(\kappa^e\) extends \(\kappa\) to a neighborhood of the evolving surface,
the normal time derivative can be expressed as
\begin{align}
    \label{eq:normal-time-derivative}
    \partial_t^{\circ} \kappa = \partial_t \kappa^e + V_\bn\, \partial_\bn \kappa^e
    \quad \text{on } \Gamma(t), \qquad \partial_\bn \kappa^e := \bn \cdot \nabla \kappa^e .
\end{align}
In particular, \(\partial_t^{\circ} \kappa = \partial_t \kappa^e\) whenever \(\kappa^e\) is constant along normals, as for the extension~\cref{eq:extension}.

We first consider Willmore flow. The weak formulation of~\cref{eq:willmore-flow} is to find \((\kappa, V_{\bn}) \in H^1(\Gamma(t)) \times H^1(\Gamma(t))\) such that
\begin{subequations}
\label{eq:willmore-weak}
\begin{align}
    ({\partial_t^{\circ} \kappa}, \psi)_{\Gamma(t)}  + \bigl(\gradG V_{\bn}, \gradG \psi\bigr)_{\Gamma(t)} - \bigl(V_{\bn}\, |\gradG \bn|^2, \psi\bigr)_{\Gamma(t)} &= 0, \\
    \label{eq:willmore-weak-velocity}
    \begin{aligned}[b]
        & (V_\bn,  \chi )_{\Gamma(t)} - \bigl(\gradG \kappa, \gradG \chi\bigr)_{\Gamma(t)} \\
        & \quad
         + \bigl(\kappa\, |\gradG \bn|^2, \chi\bigr)_{\Gamma(t)}
        - \tfrac{1}{2} \bigl(\kappa\,(\kappa-\kappa_0)^2, \chi\bigr)_{\Gamma(t)}
    \end{aligned}
    &= \kappa_0 \bigl(|\gradG \bn|^2, \chi\bigr)_{\Gamma(t)},
\end{align}
\end{subequations}
for all \((\psi, \chi) \in H^1(\Gamma(t)) \times H^1(\Gamma(t))\),
where (\(\cdot, \cdot)_{\Gamma(t)}\) denotes the \(L^2\)-inner product on \(\Gamma(t)\).
For surface diffusion~\cref{eq:surface-diffusion}, the second equation becomes simply
\begin{align}
    \label{eq:surface-diffusion-weak}
    (V_\bn,  \chi )_{\Gamma(t)} -  \bigl(\gradG \kappa, \gradG \chi\bigr)_{\Gamma(t)} = 0.
\end{align}

\section{Numerical method}
\label{sec:numerics}
Next, we show how the cut finite element method---previously
developed for solving PDEs on surfaces with \emph{prescribed} motion---can
be combined with the level set representation 
to solve the weak formulations \eqref{eq:willmore-weak}, \eqref{eq:surface-diffusion-weak} of the fourth-order geometric
flows~\eqref{eq:intro-flows} numerically.

Let \(0 = t^0 < t^1 < \dots < t^N = T\) be a partition of the time interval \([0,T]\), with variable time steps \(\Delta t^n = t^{n+1} - t^n\)
to be chosen later, cf.~\cref{sec:full-discrete-system}.
As usual, a superscript~\(n\) denotes an approximation at time
\(t^n\). In particular, \(\phi_h^n\) is the discrete level set
function and \(\Gamma^n_h = \{\phi_h^n = 0\}\) its zero level set, which approximates
\(\Gamma(t^n)\).
The discrete normal and the discrete tangential projection are
\begin{align}
    \label{eq:discrete-normal}
    \bn_h = \frac{\nabla \phi_h^n}{|\nabla \phi_h^n|}, \qquad
    \bP_h = \bI - \bn_h \otimes \bn_h,
\end{align}
and on \(\Gamma^n_h\) the surface gradient is understood as \(\gradG v = \bP \nabla v\).
For notational convenience, we suppress the subscript \(h\) for the
discrete normal and the discrete tangential projection, as they
will always be clear from the context.

\subsection{Meshes and discrete spaces}
\label{sec:mesh}
Let \(\widetilde{\cT}_h\) be a uniform Cartesian mesh of \(\overline{\Omega}\), made of squares (\(d=2\)) or cubes (\(d=3\)) of side length \(h\).
For a collection of elements \(\cT \subset \widetilde{\cT}_h\), we define the discrete base function space
\begin{equation*}
    X^{k}_h(\cT) \coloneqq \bbQ_c^k(\cT) = \bbQ^k(\cT) \cap C^0(\cT), \quad\text{where}\quad \bbQ^k(\cT) \coloneqq \bigoplus_{T\in \cT} \bbQ^k(T),
\end{equation*}
and \(\bbQ^k(T)\) is the space of polynomials of degree at most \(k\) in each variable, restricted to the element \(T\).
We write \(X^{k}_h = X^k_h(\widetilde{\cT}_h)\) for the space on the whole background mesh.
The discrete level set function satisfies \(\phi_h^n \in X_h^{k}\), and \(\Gamma^n_h = \{\bx \in \Omega : \phi_h^n(\bx) = 0\}\) is its exact zero level set; no piecewise linear approximation of the surface is made.
The curvature and the normal velocity use the same degree \(k\), as well as the recovered Hessian and the extended velocity below.
We require \(k \geqslant 2\), since the Weingarten map is obtained from a recovered Hessian of \(\phi_h^n\), see~\cref{sec:weingarten}.

\begin{figure}[htbp]
    \centering
    \begin{subfigure}[t]{0.4\linewidth}
        \centering
        \includegraphics[width=\linewidth]{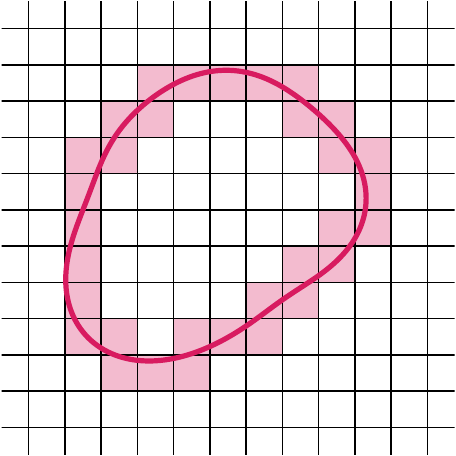}
        \caption{\(\cT^n_{h,\Gamma}\)}
        \label{fig:mesh-cut}
    \end{subfigure}
    \hspace{0.05\linewidth}
    \begin{subfigure}[t]{0.4\linewidth}
        \centering
        \includegraphics[width=\linewidth]{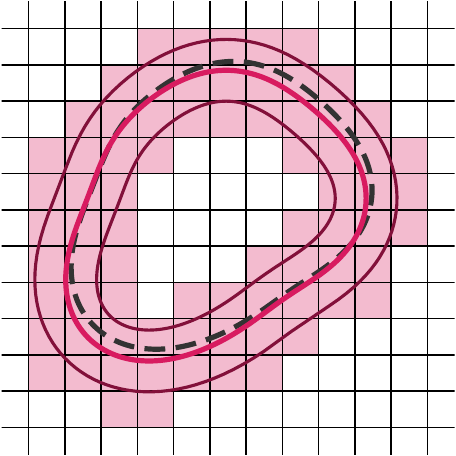}
        \caption{\(\cT^n_h\)}
        \label{fig:mesh-band}
    \end{subfigure}
    \caption{The cut elements \(\cT^n_{h,\Gamma}\) (a) and the extended active mesh \(\cT^n_h\) (b) for \(k=2\), with \(\Gamma^n_h\) (thick solid). Panel (b) also shows the level sets \(|\phi^n_h| = \delta^n\) (thin solid) and \(\Gamma^{n+1}_h\) (dashed). Every element cut by \(\Gamma^{n+1}_h\) belongs to \(\cT^n_h\), as required by~\cref{eq:band-cover}.}
    \label{fig:meshes}
\end{figure}

The elements cut by the surface are collected in the minimal active mesh
\begin{align}
    \cT_{h,\Gamma}^n = \{ T \in \widetilde{\cT}_h : T \cap \Gamma^n_h \neq \emptyset \}.
\end{align}
After discretizing the time derivative in
the weak formulation through a backward difference method,
we see that surface unknowns computed at step \(n\) are typically needed on
\(\Gamma^{n+1}_h\) at the next step. 
Following~\cite{LehrenfeldOlshanskiiXu2018},
we construct an active mesh \(\cT_h^n\) such that 
\begin{align}\label{eq:band-cover}
    \cT_{h,\Gamma}^{n+1} \subset \cT_h^n .
\end{align}
The extended active mesh is defined as
\begin{align}\label{eq:band}
    \cT_h^n = \cT_{h,\Gamma}^n \cup
    \Bigl\{ T\in\widetilde{\cT}_h : \min_{\bx\in\cN(T)} |\phi_h^n(\bx)| \leqslant \delta^n \Bigr\},
    \qquad
    \delta^n = c_\delta\,\Delta t^n \max_{\Gamma^{n-1}_h} |V^n_{\bn,h}| + \alpha h,
\end{align}
where \(\cN(T)\) is the set of Lagrange nodes of \(\phi_h^n\) on \(T\), and \(V^n_{\bn,h}\) is the normal velocity computed on \(\Gamma^{n-1}_h\) in the previous time step.
The first term in \(\delta^n\) estimates how far the surface moves in one step, and \(c_\delta > 1\) allows the speed to increase.
We add the term \(\alpha h\) as a safety margin, since \(\phi_h^n\) is
only approximately a distance function.
In the first time step, where no previous velocity is available, the band consists of the cut elements and all elements sharing at least a vertex with them.
We write \(X^{k,n}_h = X^k_h(\cT^n_h)\), \(X^{k,n}_{h,\Gamma} = X^k_h(\cT^n_{h,\Gamma})\), and \(\Omega_h^n = \bigcup_{T \in \cT_h^n} T\).
The two meshes are illustrated in \cref{fig:meshes}.

\subsection{Discrete system}
\label{sec:discrete-interface-forces}

The curvature and the normal velocity are sought in
\begin{align}
    Y_h^{n} = X^{k,n}_h.
\end{align}
The surface forms from~\cref{ssec:weak-formulation} are evaluated on \(\Gamma^n_h\), with the recovered Weingarten map \(\bW^n_h\) of \cref{sec:weingarten} in place of \(\gradG \bn\). 
We add the normal-gradient stabilization~\cite{BurmanHansboLarson2018,GrandeLehrenfeldReusken2018}
\begin{align}
    \label{eq:stab-curvature}
    s_{\kappa,h}(v, w) = \gamma_\kappa\, h\, \bigl( \bn \cdot \nabla v,\, \bn \cdot \nabla w \bigr)_{\cT^n_h}, \qquad \gamma_\kappa > 0.
\end{align} 
This term provides control of the discrete functions on all of \(\Omega_h^n\), independently of how \(\Gamma^n_h\) cuts the background mesh. It also weakly enforces that
\(\kappa_h\) is nearly constant in the normal direction.
Thus, \(\kappa_h\) acts as a proxy for the extension
in~\cref{eq:normal-time-derivative}, and \(\partial_t^{\circ} \kappa\)
is approximated by the backward difference \((\kappa_h^{n+1} -
\kappa_h^{n})/\Delta t^n\) on \(\Gamma^n_h\).
One time step for~\cref{eq:willmore-weak} then reads: find
\((\kappa^{n+1}_h, V^{n+1}_{\bn,h}) \in Y_h^{n} \times Y_h^{n}\)
such that for all
\((\psi_h, \chi_h) \in Y_h^{n} \times Y_h^{n}\),
\begin{subequations}
\label{eq:full-discrete-willmore}
\begin{align}
    \label{eq:discrete-curvature-evolution}
    \begin{aligned}[b]
        & \frac{1}{\Delta t^n} (\kappa_h^{n+1}, \psi_h)_{\Gamma^n_h} + \bigl(\gradG V^{n+1}_{\bn,h}, \gradG \psi_h\bigr)_{\Gamma^n_h} \\
        & \quad - \bigl(V^{n+1}_{\bn,h}\, |\bW^n_h|^2, \psi_h\bigr)_{\Gamma^n_h}
        + \frac{1}{\Delta t^n} s_{\kappa,h}(\kappa_h^{n+1}, \psi_h)
    \end{aligned}
    &= \frac{1}{\Delta t^n}(\kappa_h^{n}, \psi_h)_{\Gamma^n_h}, \\
    \label{eq:discrete-velocity}
    \begin{aligned}[b]
        & (V^{n+1}_{\bn,h}, \chi_h)_{\Gamma^n_h} - \bigl(\gradG \kappa_h^{n+1}, \gradG \chi_h\bigr)_{\Gamma^n_h} 
        + \bigl(\kappa_h^{n+1}\, |\bW^n_h|^2, \chi_h\bigr)_{\Gamma^n_h}
        \\
        & \quad 
        + s_{\kappa,h}(V^{n+1}_{\bn,h}, \chi_h) 
        - \tfrac{1}{2} \bigl((\kappa_h^{n+1}-\kappa_0)\,\kappa_h^{n}(\kappa_h^{n}-\kappa_0), \chi_h\bigr)_{\Gamma^n_h}
    \end{aligned}
    &= \kappa_0 \bigl(|\bW^n_h|^2, \chi_h\bigr)_{\Gamma^n_h},
\end{align}
\end{subequations}
where the cubic term has been linearized by evaluating two of its three factors at \(\kappa_h^n\).
For surface diffusion, \cref{eq:discrete-velocity} is replaced by
\begin{align}
    \label{eq:discrete-velocity-sd}
    (V^{n+1}_{\bn,h}, \chi_h)_{\Gamma^n_h} - \bigl(\gradG \kappa_h^{n+1}, \gradG \chi_h\bigr)_{\Gamma^n_h} + s_{\kappa,h}(V^{n+1}_{\bn,h}, \chi_h) = 0.
\end{align}

\subsection{Weingarten map and discrete mean curvature vector}
\label{sec:weingarten}
The evaluation of the Weingarten map \(\gradG \bn\)
in the discrete formulation~\cref{eq:full-discrete-willmore} is non-trivial, 
since the discrete normal \(\bn\) is only piecewise smooth and discontinuous across element boundaries.
Directly differentiating the discrete normal field \(\bn\) typically leads
to too crude an approximation of the Weingarten map~\cite{BarrettGarckeNurnberg2020}.
Instead, we employ a recovery technique 
inspired by \cite{PicassoAlauzetBorouchaki2011,LakkisPryer2011},
where a discrete representation of the Weingarten map $\bW^n_h$ is computed from
a recovered Hessian $ \bS^n_h$ via
\begin{align}
    \bW^n_h = \frac{1}{|\nabla \phi^n_h|}\, \bP \bS^n_h\, \bP.
\end{align}
This recovered Hessian 
\(\bS^n_h \in \bbS^n_h := [X^{k,n}_{h,L}]^{d\times d}_{\mathrm{sym}}\) is simply the \(L^2\) projection of the distributional Hessian of \(\phi^n_h\) computed on a band of elements 
\begin{align}
    \label{eq:weingarten-band}
    \cT^n_{h,L} = \cT_{h,\Gamma}^n \cup
    \Bigl\{ T\in\widetilde{\cT}_h : \min_{\bx\in\cN(T)} |\phi_h^n(\bx)| \leqslant c_L h \Bigr\},
    \qquad c_L > 0,
\end{align}
using an integration by parts rule to avoid computing second derivatives of \(\phi^n_h\),
\begin{align}
  ( \bS^n_h , \bPsi)_{\Omega^n_L}
  \;=\;
  - ( \nabla\phi^n_h , \nabla\!\cdot\bPsi)_{\Omega^n_L}
  \;+\;
  ( \nabla\phi^n_h , \bPsi\,\bnu)_{\partial\Omega^n_L}
  \qquad \forall\, \bPsi\in\bbS^n_h.
\end{align}
Here, we set \(X^{k,n}_{h,L} = X^{k}_h(\cT^n_{h,L})\)
and \(\Omega^n_L = \bigcup_{T \in \cT^n_{h,L}} T\), with outward unit normal \(\bnu\).
The constant \(c_L\) is chosen so that the cut elements are at least one element layer away from \(\partial\Omega^n_L\), and we use \(c_L = 2\) in all experiments. 

To initialize the curvature, \(\kappa_h^0 = \bH_h^0 \cdot \bn\), and to reset it after a pinch-off (see \cref{subsection:pinch-off}), we compute the discrete mean curvature vector \(\bH_h^{n} \in [X^{k,n}_{h,\Gamma}]^d\) of \(\Gamma^n_h\) from
\begin{align}
    \label{eq:discrete-curvature-vector}
    (\bH_h^{n}, \bpsi_h)_{\Gamma^n_h} + s_{\bH,h}(\bH_h^{n}, \bpsi_h)
        &= -(\gradG \mathrm{id}_{\Gamma^n_h}, \gradG \bpsi_h)_{\Gamma^n_h}
        \qquad \forall\, \bpsi_h \in [X^{k,n}_{h,\Gamma}]^d,
\end{align} 
with the stabilization from~\cite{LarsonZahedi2020},
\begin{align}
    \label{eq:stab-larson-zahedi}
    s_{\bH,h}(\bv,\bw) = \sum_{j=1}^{k} c_{F,j} \bigl( h^{2(j-1)} [\partial^j_{\bn} \bv], [\partial^j_{\bn} \bw] \bigr)_{\cF(\cT^n_{h,\Gamma})} + \sum_{j=1}^{k} c_{\Gamma,j}\, \bigl( h^{2(j-1)}\, \partial^j_{\bn} \bv, \partial^j_{\bn} \bw \bigr)_{\Gamma^n_h},
\end{align}
with \(c_{F,j}, c_{\Gamma,j} > 0\), where \(\cF(\cT^n_{h,\Gamma})\) is the set of interior facets of \(\cT^n_{h,\Gamma}\), \([\cdot]\) denotes the jump of a function across a facet \(F\), and \(\partial^j_{\bn}\) refers to the \(j\)-th directional derivative in 
the normal direction associated with the relevant facet or surface.
Here, we also use the shorthand notation $(\cdot,\cdot)_{\cF(\cT^n_{h,\Gamma})}$ for the sum of the inner products over all facets in $\cF(\cT^n_{h,\Gamma})$.

\subsection{Velocity extension and level set transport}
\label{sec:transport}
To begin with, the level set equation~\cref{eq:level-set-transport}
only holds on \(\Gamma(t)\), while the level set function is defined
on all of \(\widetilde{\cT}_h\).
We therefore need to extend \(V_\bn \bn\) to a velocity field
\(\bu_{\mathrm{ext}}\) on \(\Omega\) and transport the level set
function by
\begin{align}
    \label{eq:level-set-advection}
    \partial_t \phi + \bu_{\mathrm{ext}} \cdot \nabla \phi = 0
        \quad \text{in } \Omega,
\end{align}
which coincides with~\cref{eq:level-set-transport} on \(\Gamma(t)\), since \(\bu_{\mathrm{ext}} = V_\bn \bn\) there.
Let \(\cpG_{\Gamma^n_h}(\bx)\) be the closest point to \(\bx\) on the zero level set of the piecewise cubic interpolant of the nodal values of \(\phi^n_h\), computed with the algorithm of~\cite{Saye2014}. This interpolant is used only to compute closest points, and its degree is independent of \(k\).
The extended velocity \(\bu^{n+1}_{\mathrm{ext}} \in [X^{k}_h]^d\) is defined by its nodal values,
\begin{align}
    \bu^{n+1}_{\mathrm{ext}}(\bx_j) = V^{n+1}_{\bn,h}(\by_j)\, \bn(\by_j), \qquad \by_j = \cpG_{\Gamma^n_h}(\bx_j).
\end{align}
Then \cref{eq:level-set-advection} is discretized with the backward Euler method in time and continuous interior penalty (CIP) stabilization in space, leading to the discrete problem: find \(\phi^{n+1}_h \in X_{h}^{k}\) such that for all \(\psi_h \in X_{h}^{k}\),
\begin{align}
    \label{eq:level-set-discrete}
    \Bigl(\frac{\phi^{n+1}_h - \phi^{n}_h}{\Delta t^n} + \bu^{n+1}_{\mathrm{ext}} \cdot \nabla \phi^{n+1}_h,\ \psi_h\Bigr)_{\Omega}
    + \gamma_{\phi} \bigl( |\bu^{n+1}_{\mathrm{ext}}|\, h^2 [\nabla \phi^{n+1}_h], [\nabla \psi_h] \bigr)_{\cF_h^i} = 0,
\end{align}
where \(\cF_h^i\) is the set of interior facets of \(\widetilde{\cT}_h\) and \(\gamma_\phi > 0\).
Every \(N_{\mathrm{r}}\) time steps, \(\phi^n_h\) is reinitialized to a signed distance function by replacing its nodal values with the distance to the closest point on \(\Gamma^n_h\),
\begin{align}
    \phi^{n}_h(\bx_j) \gets \operatorname{sign}\bigl(\phi^n_h(\bx_j)\bigr)\, \bigl|\bx_j - \cpG_{\Gamma^n_h}(\bx_j)\bigr|.
\end{align}
\subsection{Time stepping}
\label{sec:full-discrete-system}
To adjust for multiple time scales in the geometric evolution, the
time step is chosen adaptively. 
Since \cref{eq:full-discrete-willmore} is solved on the frozen surface \(\Gamma^n_h\), we limit the distance the surface can move in one step. Given an initial step \(\Delta t^0\), we set
\begin{align}
    \label{eq:adaptive-dt}
    \Delta t^{n+1} = \max\Bigl\{ \Delta t_{\min},\;
        \min\Bigl\{
        \frac{\varepsilon}{\max_{\Gamma^n_h} |V^{n+1}_{\bn,h}|},\;
        \beta\, \Delta t^{n},\;
        \Delta t_{\max} \Bigr\}\Bigr\},
\end{align}
where \(\varepsilon > 0\) is a prescribed length and \(\beta > 1\) limits the growth of the step size.
The surface then moves a distance of at most roughly \(\varepsilon\) per step, unless this would require a step smaller than \(\Delta t_{\min}\). 
The method is summarized in~\cref{alg:time-stepping}, where the discrete system is~\cref{eq:full-discrete-willmore} for Willmore flow, with or without spontaneous curvature, and \cref{eq:discrete-curvature-evolution,eq:discrete-velocity-sd} for surface diffusion.

The level set formulation handles topological changes naturally.
The curvature evolution~\cref{eq:curvature-evolution}, however,
assumes a smoothly evolving surface and does not hold through a
topological change. For example, right after a pinch-off, the newly created tips
are sharp and the transported curvature is inaccurate there. Therefore,
after a pinch-off is detected the curvature is reset to \(\kappa_h^n = \bH_h^n
\cdot \bn\), using~\cref{eq:discrete-curvature-vector}, see the discussion in \cref{subsection:pinch-off}. 

\begin{algorithm}
\caption{Time stepping for Willmore flow and surface diffusion}
\label{alg:time-stepping}
\begin{algorithmic}[1]
\Require Initial level set function \(\phi^0\), initial step \(\Delta t^0\), final time \(T\)
\State Interpolate \(\phi^0\) to obtain \(\phi^0_h\)
\If{\(\phi^0\) is not a signed distance function}
    \State Reinitialize \(\phi^0_h\) as in~\cref{sec:transport}
\EndIf
\State Compute \(\bH^0_h\) from~\cref{eq:discrete-curvature-vector} and set \(\kappa^0_h = \bH^0_h \cdot \bn\)
\State \(n \gets 0\), \(t^0 \gets 0\)
\While{\(t^n < T\)}
    \State Construct \(\Gamma^n_h\) and the active mesh \(\cT^n_h\), and recover \(\bW^n_h\) from \(\phi^n_h\)
    \State Solve the discrete system for \((\kappa^{n+1}_h, V^{n+1}_{\bn,h})\)
    \State Extend \(V^{n+1}_{\bn,h}\) to \(\bu^{n+1}_{\mathrm{ext}}\)
    \State Solve~\cref{eq:level-set-discrete} for \(\phi^{n+1}_h\)
    \If{\((n+1) \bmod N_{\mathrm{r}} = 0\)}
        \State Reinitialize \(\phi^{n+1}_h\)
    \EndIf
    \State Compute \(\Delta t^{n+1}\) from~\cref{eq:adaptive-dt}
    \State \(t^{n+1} \gets t^n + \Delta t^n\), \(n \gets n+1\)
\EndWhile
\end{algorithmic}
\end{algorithm}

\section{Numerical experiments}
\label{sec:experiments}
To demonstrate the performance of our proposed method,
this section presents a number of numerical experiments, 
where we present results for surface diffusion, Willmore flow with and without spontaneous curvature, as well as examples with large deformations and pinch-off.
Our method is implemented in Julia based on the
open-source finite element library~\texttt{Gridap.jl}~\cite{BadiaVerdugo2020,VerdugoBadia2022}, and its extension modules for unfitted discretization, \texttt{GridapEmbedded.jl}, and parallel assembly, \texttt{GridapDistributed.jl},~\cite{BadiaMartinVerdugo2022}.
The quadrature rules on \(\Gamma^n_h\) and on the cut elements are obtained from \texttt{algoim}~\cite{algoim,Saye2022}, called through the Julia package~\texttt{Algoim.jl}~\cite{algoimwrapper}.
For~\cref{eq:full-discrete-willmore} we use the direct solver MUMPS~\cite{MUMPS:1,MUMPS:2}, which we call from PETSc~\cite{petsc-web-page,petsc-user-ref,petsc-efficient} by way of \texttt{GridapPETSc.jl}. The level set system~\cref{eq:level-set-discrete} is solved with GMRES and a Jacobi preconditioner.

In all experiments, we take \(k = 2\), so that the discrete fields are globally continuous and piecewise quadratic in each variable.
The stabilization parameters are \(\gamma_\kappa = 0.1\) in~\cref{eq:stab-curvature}, \(c_{F,j} = c_{\Gamma,j} = 10^{-3}\) for \(j = 1, 2\) in~\cref{eq:stab-larson-zahedi}, and \(\gamma_\phi = 10^{-2}\) in~\cref{eq:level-set-discrete}. The level set function is reinitialized every \(N_{\mathrm{r}} = 5\) time steps.
We use \(c_\delta = 2\) and \(\alpha = 0.3\) in~\cref{eq:band}.
The discrete energy reported in the experiments is computed as \(\frac12\int_{\Gamma^n_h}(\kappa^n_h - \kappa_0)^2\,dS\), i.e., the discrete counterpart of~\cref{eq:helfrich-energy} evaluated with the transported curvature \(\kappa^n_h\).
The area is computed as \(\int_{\Gamma^n_h} 1\,dS\), and the enclosed volume by the divergence theorem as \(\frac1d\int_{\Gamma^n_h}\bx\cdot\bn\,dS\), with \(\bn\) from~\cref{eq:discrete-normal}. All three quantities are evaluated with the same \texttt{algoim} quadrature on \(\Gamma^n_h\) that is used in the discrete problems.
In the three-dimensional experiments, where the time step is adaptive, we use \(\Delta t^0 = 10^{-5}\), \(\beta = 1.1\), and \(\Delta t_{\min} = \varepsilon h^3\) in~\cref{eq:adaptive-dt}. The lower bound is reached only in the pinch-off experiment with surface diffusion.
It is known that under surface diffusion, the radius \(r\) of a neck close to pinch-off decreases with a velocity proportional to \(r^{-3}\)~\cite{BernoffBertozziWitelski1998,WongMiksisVoorheesEtAl1998}.
Up to a constant, \(\varepsilon h^3\) is then the time in which a neck of radius \(h\) moves a distance~\(\varepsilon\).
The parameters that differ between the three-dimensional experiments are listed in \cref{tab:parameters-3d}.

\begin{table}[ht]
    \centering
    \caption{Parameters for the three-dimensional experiments.}
    \label{tab:parameters-3d}
    \begin{tabular}{lcccccc}
        \hline
        Initial shape & \(\kappa_0\) & Size of \(\Omega\) & \(h\) & \(\Delta t_{\max}\) & \(\varepsilon\) & \(T\) \\
        \hline
        \multicolumn{7}{l}{\textit{Willmore flow}} \\
        Ellipsoid     & 0      & \(7\times4\times4\) & 0.0625 & \(5\cdot10^{-3}\) & \(6.25\cdot10^{-3}\) & 3 \\
        Torus         & 0      & \(4\times4\times2\) & 0.0625 & \(5\cdot10^{-3}\) & \(6.25\cdot10^{-3}\) & 0.4 \\
        \hline
        \multicolumn{7}{l}{\textit{Willmore flow with spontaneous curvature}} \\
        Ellipsoid     & \(-1\) & \(6.5\times4.5\times4.5\) & 0.0625 & \(1\cdot10^{-2}\) & \(6.25\cdot10^{-3}\) & 5 \\
        Short capsule & \(-2\) & \(6\times3\times3\) & 0.0625 & \(5\cdot10^{-3}\) & \(6.25\cdot10^{-3}\) & 1 \\
        Long capsule  & \(-3\) & \(8\times3\times3\) & 0.0625 & \(5\cdot10^{-3}\) & \(6.25\cdot10^{-3}\) & 0.3 \\
        \hline
        \multicolumn{7}{l}{\textit{Surface diffusion}} \\
        Ellipsoid     & --     & \(7\times3.5\times3.5\) & 0.0625 & \(5\cdot10^{-3}\) & \(6.25\cdot10^{-3}\) & 1.5 \\
        Rod           & --     & \(9\times2.25\times2.25\) & 0.0489 & \(1\cdot10^{-3}\) & \(2.5\cdot10^{-3}\) & 0.4 \\
        \hline
    \end{tabular}
\end{table}

\subsection{Convergence for Willmore flow}
\label{sec:exp-convergence}
We start by assessing the convergence of our method for Willmore flow  with \(\kappa_0 = 0\) in two dimensions, where an exact solution is available. 
A circle of radius \(R(t)\) remains a circle, with \(\kappa = -1/R\) and \(|\gradG \bn|^2 = 1/R^2\), so~\cref{eq:willmore-flow} gives \(V_\bn = 1/(2R^3)\).
Hence \(\dot R = 1/(2R^3)\), and \(R(t) = \bigl(R_0^4 + 2t\bigr)^{1/4}\).
We take \(R_0 = 1\) and \(T = 1\). The domain is \(\Omega = [-2.4, 2.4]^2\), and we use four meshes with \(h = 0.12\), \(0.06\), \(0.03\), and \(0.015\). 
The time step is uniform and refined together with the mesh setting \(\Delta t = h/12\). 
The initial level set function is \(\phi^0(\bx) = |\bx| - R_0\).

\begin{figure}[ht]
    \centering
    \includegraphics[width=0.6\linewidth]{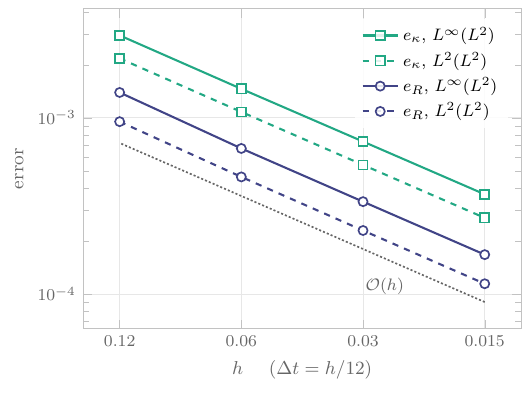}
    \caption{Errors in the radius, \(e_R\), and in the curvature, \(e_\kappa\), for Willmore flow of a circle, with \(h\) and \(\Delta t = h/12\) refined together.}
    \label{fig:convergence}
\end{figure}

We measure the errors in the radius and in the curvature on \(\Gamma^n_h\),
\begin{align}
    e_R^n = |\bx| - R(t^n), \qquad e_\kappa^n = \kappa_h^n + \frac{1}{R(t^n)},
\end{align}
in the norms
\begin{align}
    \|e\|_{L^\infty(L^2)} = \max_{n} \|e^n\|_{L^2(\Gamma^n_h)}, \qquad
    \|e\|_{L^2(L^2)} = \Bigl( \sum_{n} \Delta t\, \|e^n\|_{L^2(\Gamma^n_h)}^2 \Bigr)^{1/2}.
\end{align}
The errors displayed in~\cref{fig:convergence} show that
the observed convergence rates for the radius and the curvature lie between \(0.99\) and \(1.06\) in both norms.
While we do not provide a convergence analysis of the fully discrete method, first-order convergence is consistent with the time discretization:
the backward differences, the linearization, and solving on the frozen surface \(\Gamma^n_h\) all introduce \(O(\Delta t)\) errors.

\subsection{Relaxation of an ellipsoid}
\label{sec:exp-ellipsoid}
\begin{figure}[ht]
    \centering
    \begin{subfigure}[c]{0.66\linewidth}
        \centering
        \begin{subfigure}{0.32\linewidth}
            \centering
            \includegraphics[width=\linewidth, trim=44 349 44 349, clip]{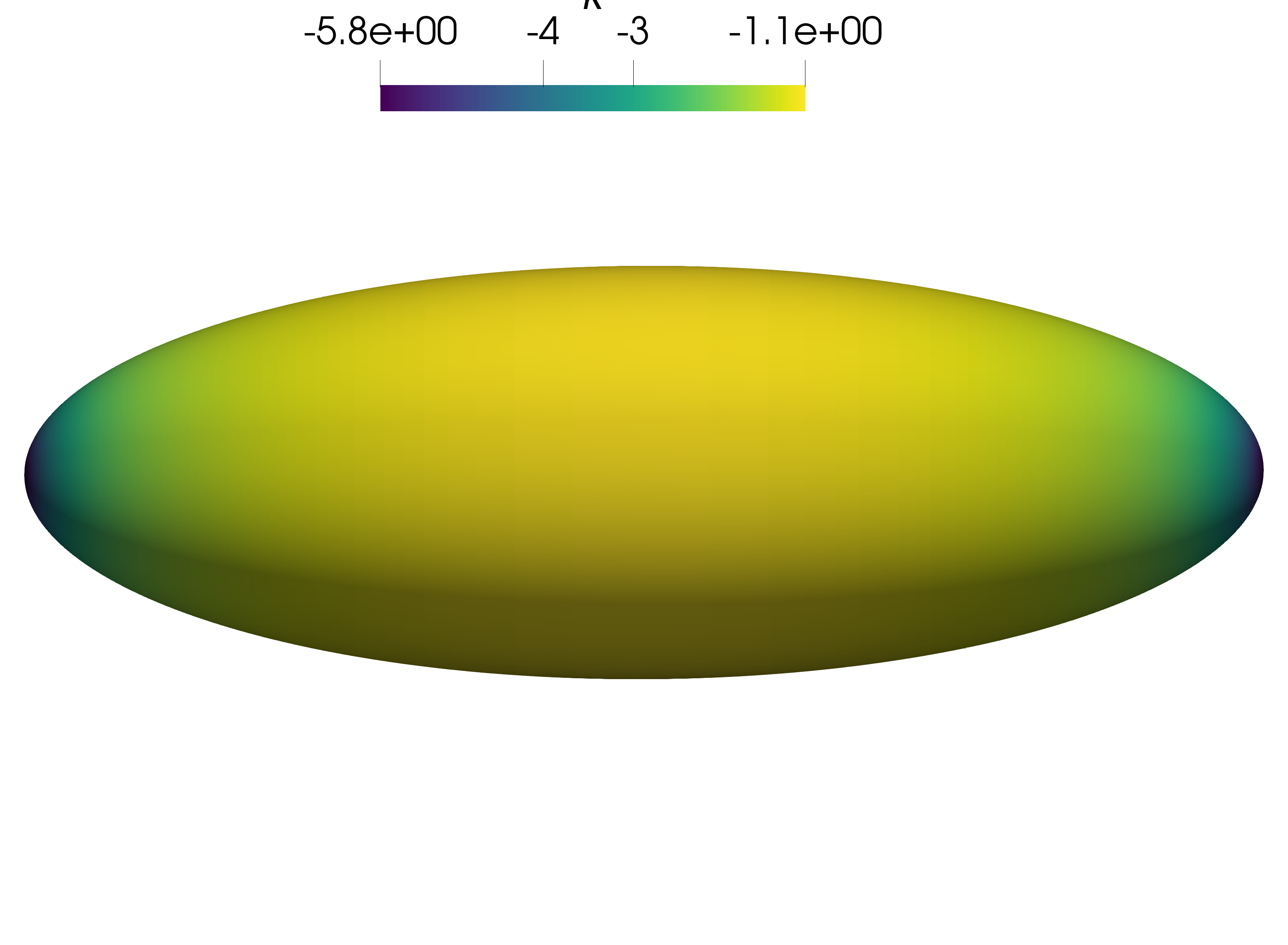}
            \caption*{\(t = 0\)}
        \end{subfigure}\hfill
        \begin{subfigure}{0.32\linewidth}
            \centering
            \includegraphics[width=\linewidth, trim=44 349 44 349, clip]{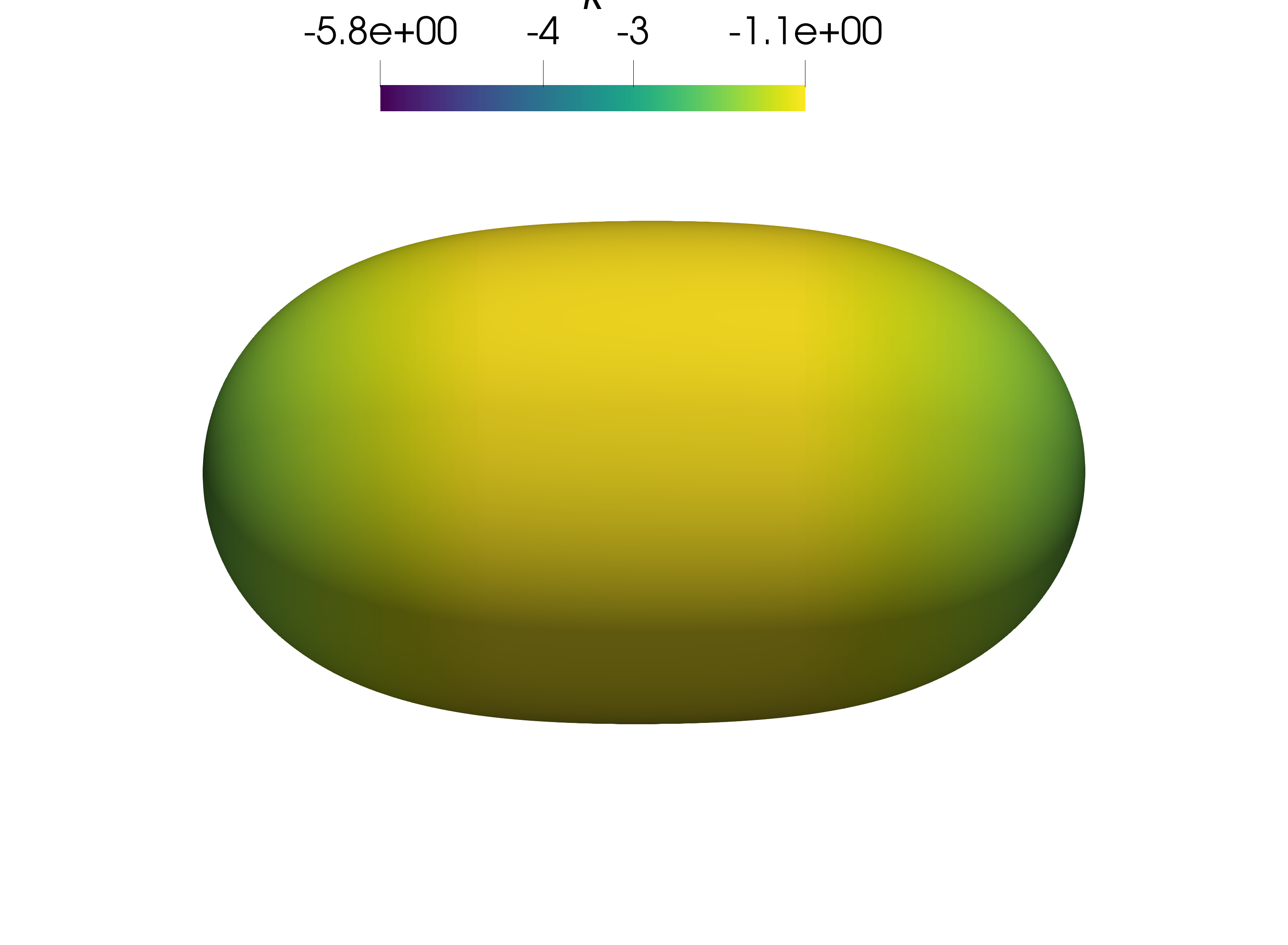}
            \caption*{\(t = 0.270\)}
        \end{subfigure}\hfill
        \begin{subfigure}{0.32\linewidth}
            \centering
            \includegraphics[width=\linewidth, trim=44 349 44 349, clip]{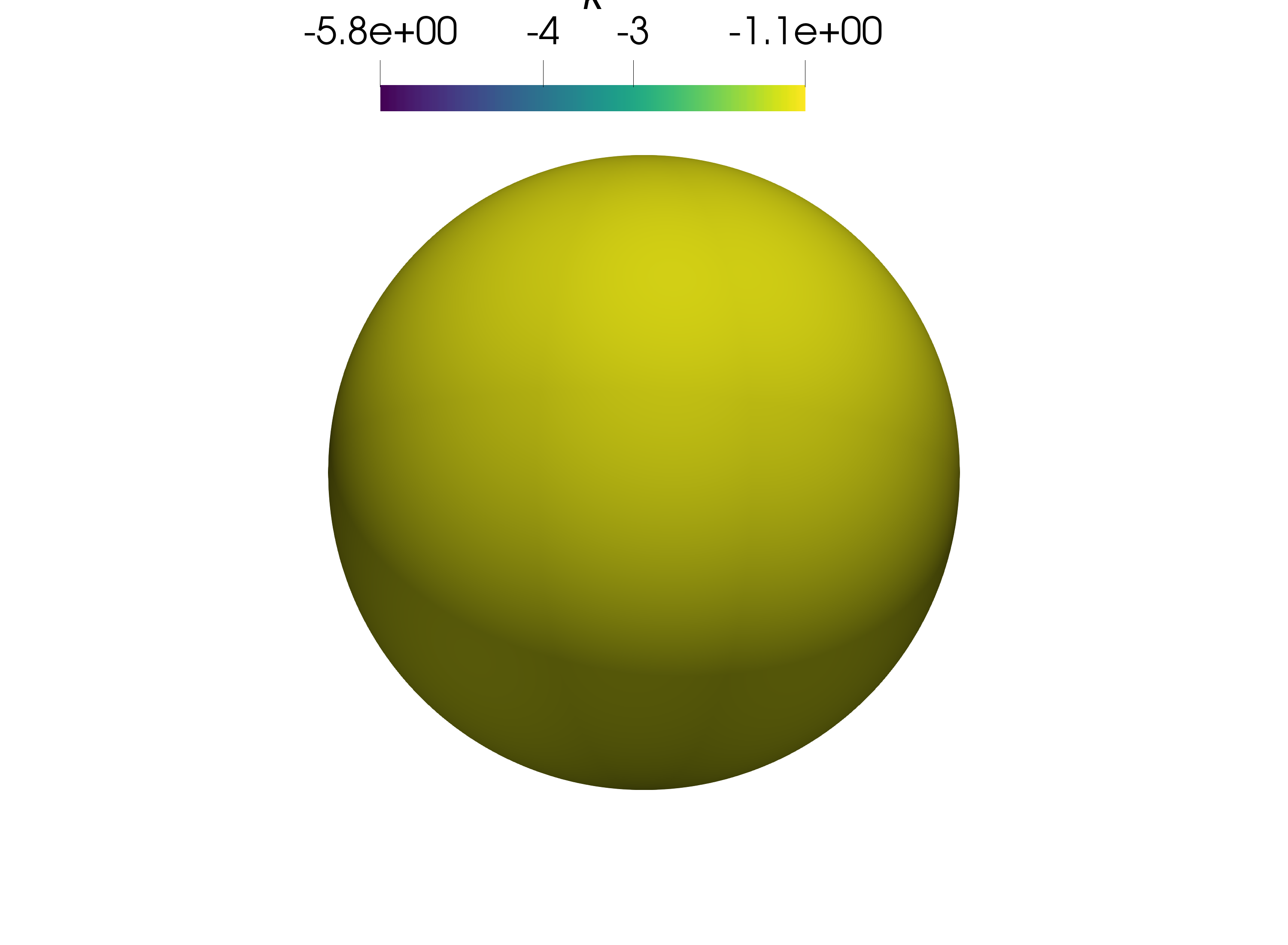}
            \caption*{\(t = 3\)}
        \end{subfigure}
        \caption{Willmore flow}
        \label{fig:ellipsoid-willmore}
    \end{subfigure}
    \hfill
    \begin{subfigure}[c]{0.32\linewidth}
        \centering
        \includegraphics{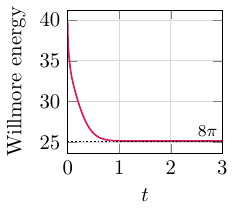}
        \caption{Willmore energy}
        \label{fig:ellipsoid-energy-willmore}
    \end{subfigure}

    \medskip
    \begin{subfigure}[c]{0.66\linewidth}
        \centering
        \begin{subfigure}{0.32\linewidth}
            \centering
            \includegraphics[width=\linewidth, trim=44 162 44 162, clip]{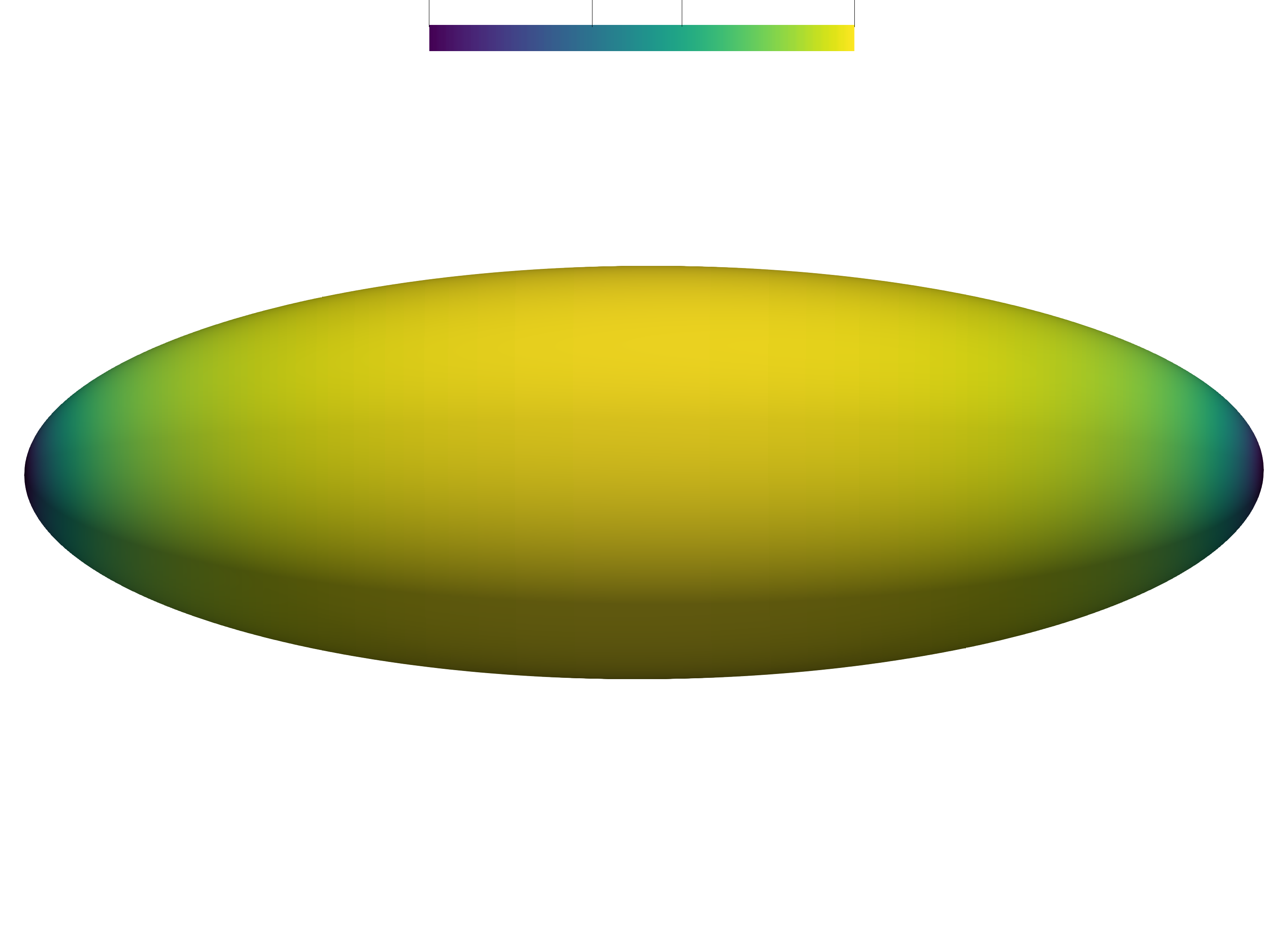}
            \caption*{\(t = 0\)}
        \end{subfigure}\hfill
        \begin{subfigure}{0.32\linewidth}
            \centering
            \includegraphics[width=\linewidth, trim=44 162 44 162, clip]{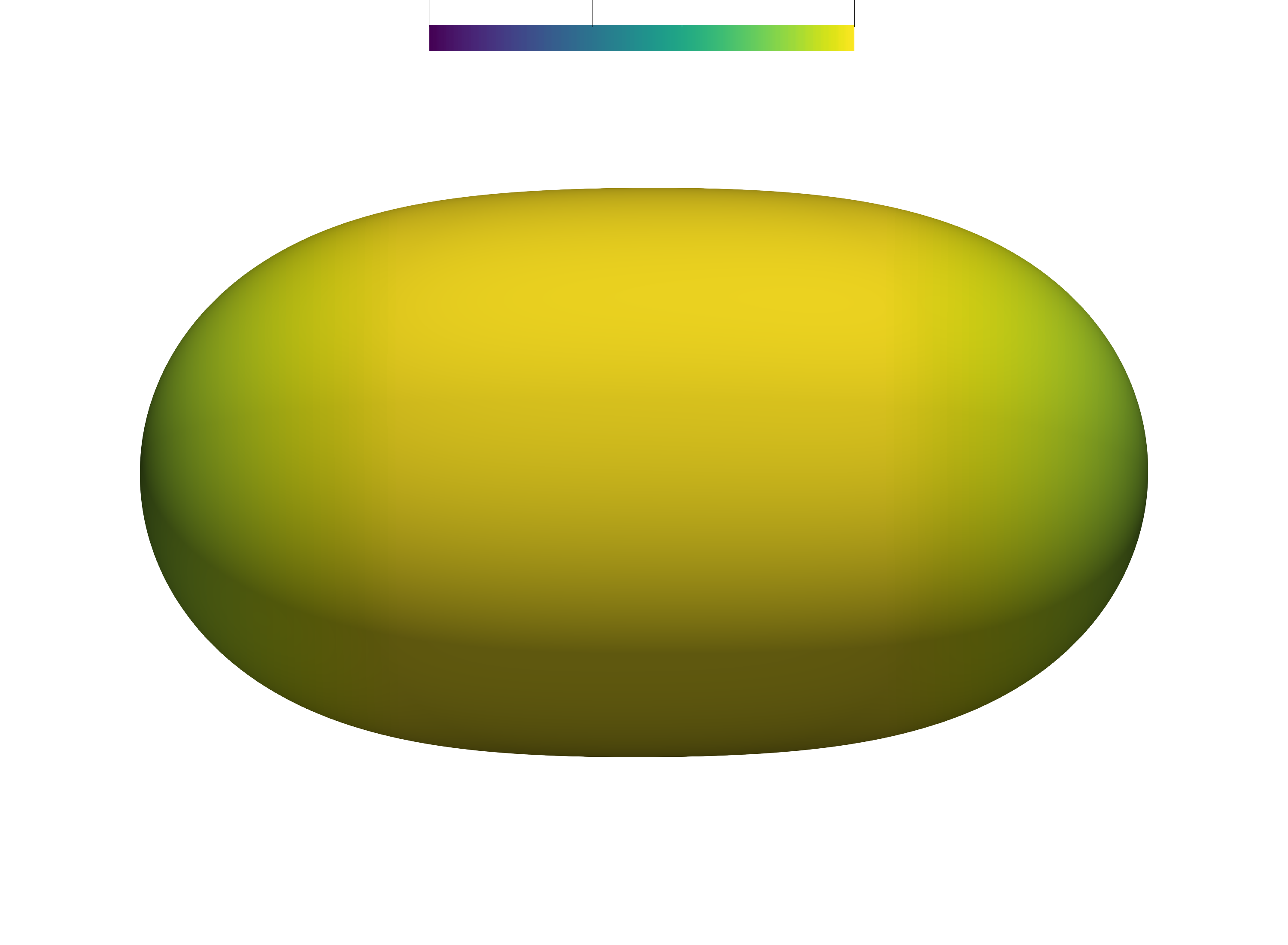}
            \caption*{\(t = 1.013\)}
        \end{subfigure}\hfill
        \begin{subfigure}{0.32\linewidth}
            \centering
            \includegraphics[width=\linewidth, trim=44 162 44 162, clip]{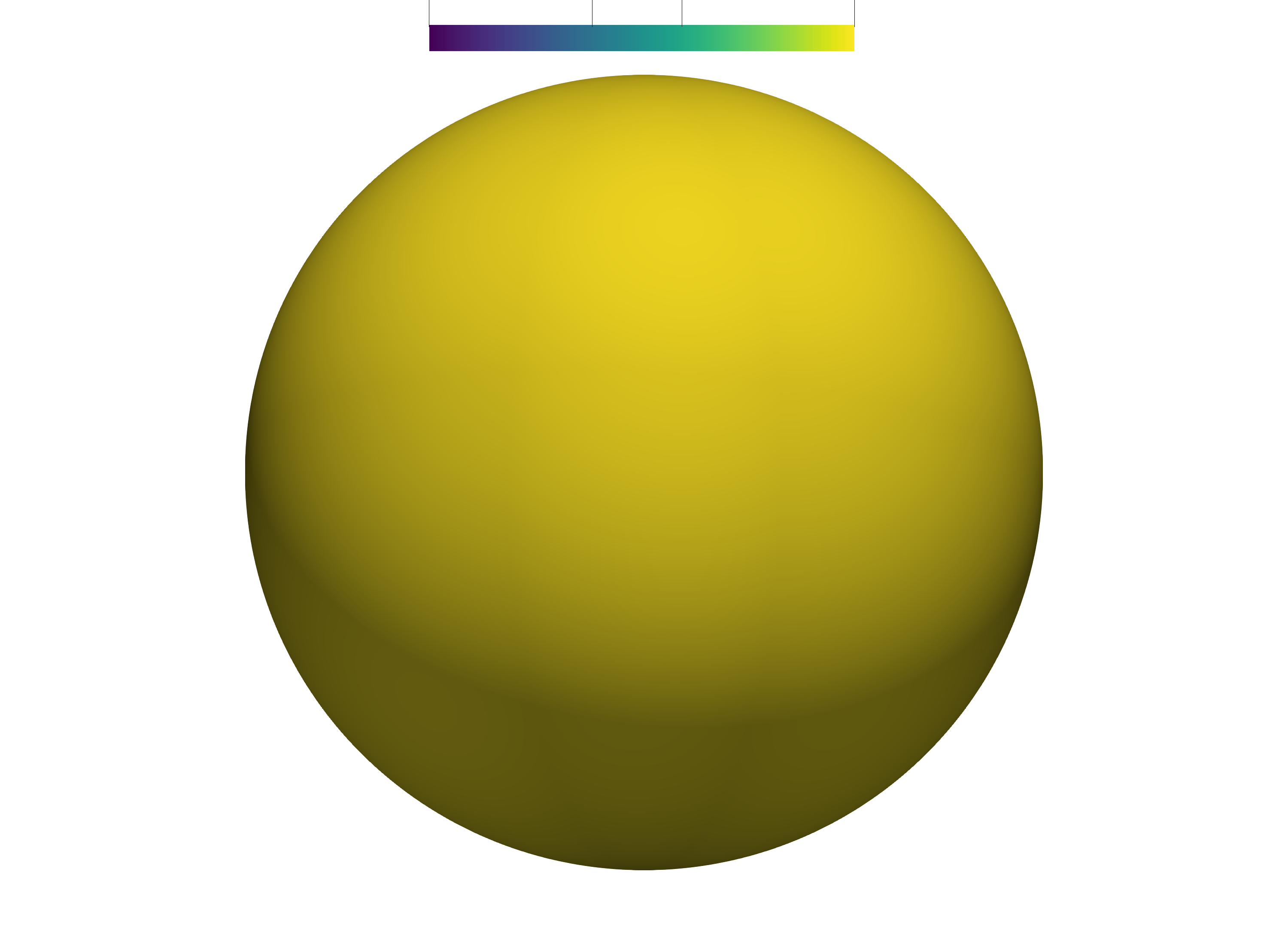}
            \caption*{\(t = 5\)}
        \end{subfigure}
        \caption{Willmore flow with spontaneous curvature}
        \label{fig:ellipsoid-helfrich}
    \end{subfigure}
    \hfill
    \begin{subfigure}[c]{0.32\linewidth}
        \centering
        \includegraphics{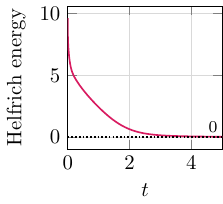}
        \caption{Helfrich energy}
        \label{fig:ellipsoid-energy-helfrich}
    \end{subfigure}

    \medskip
    \begin{subfigure}[c]{0.66\linewidth}
        \centering
        \begin{subfigure}{0.32\linewidth}
            \centering
            \includegraphics[width=\linewidth, trim=44 393 44 393, clip]{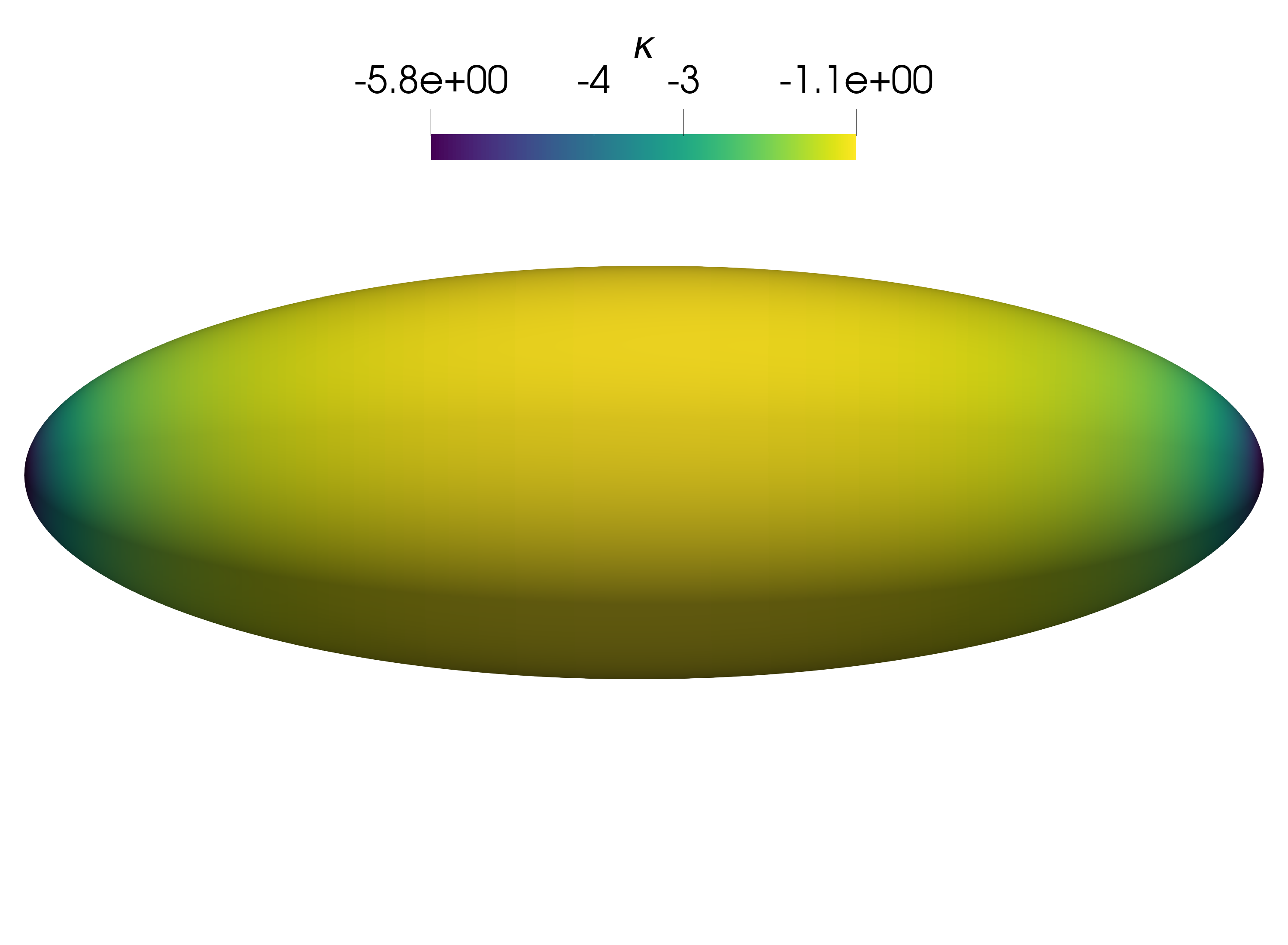}
            \caption*{\(t = 0\)}
        \end{subfigure}\hfill
        \begin{subfigure}{0.32\linewidth}
            \centering
            \includegraphics[width=\linewidth, trim=44 393 44 393, clip]{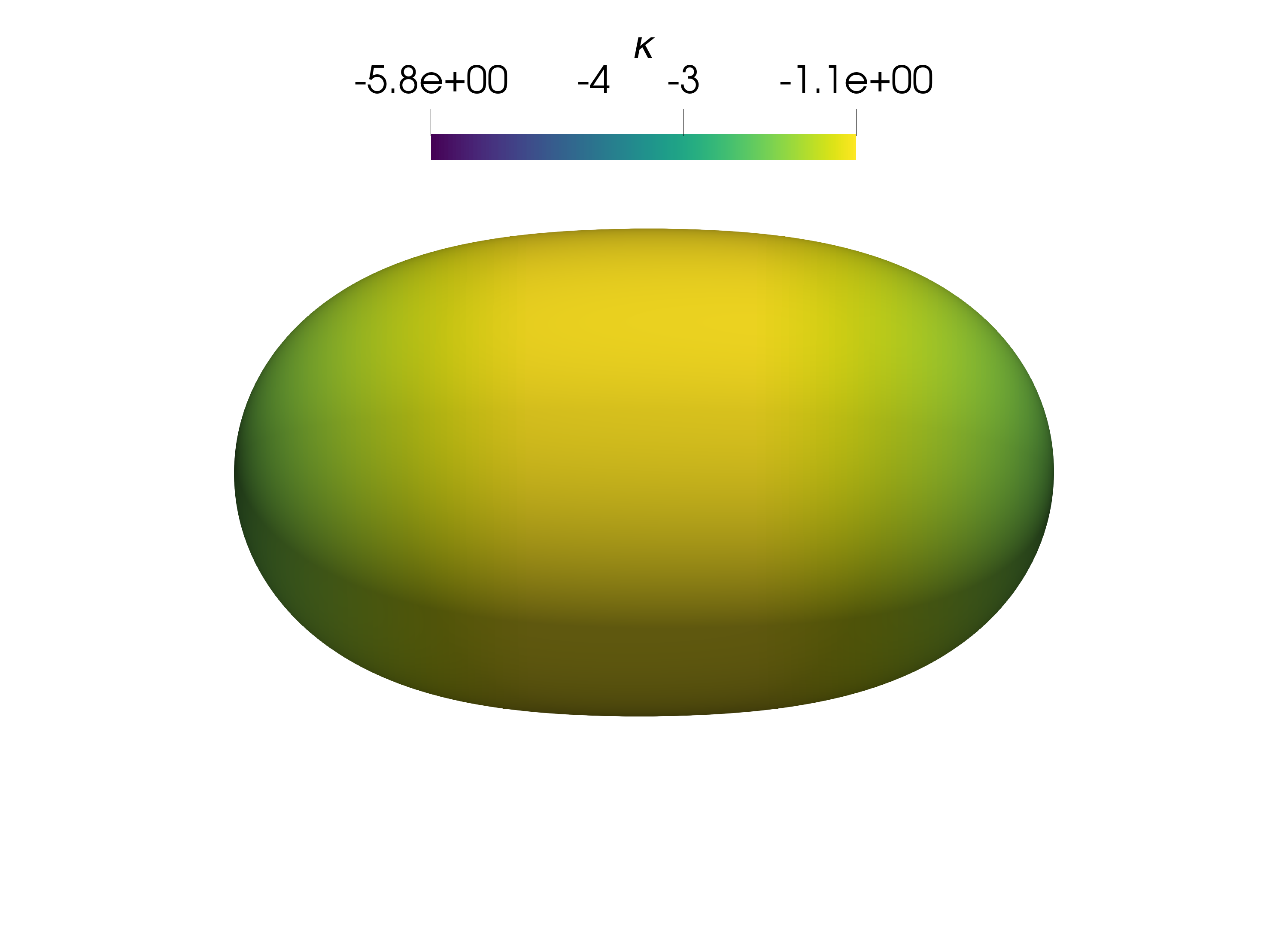}
            \caption*{\(t = 0.332\)}
        \end{subfigure}\hfill
        \begin{subfigure}{0.32\linewidth}
            \centering
            \includegraphics[width=\linewidth, trim=44 393 44 393, clip]{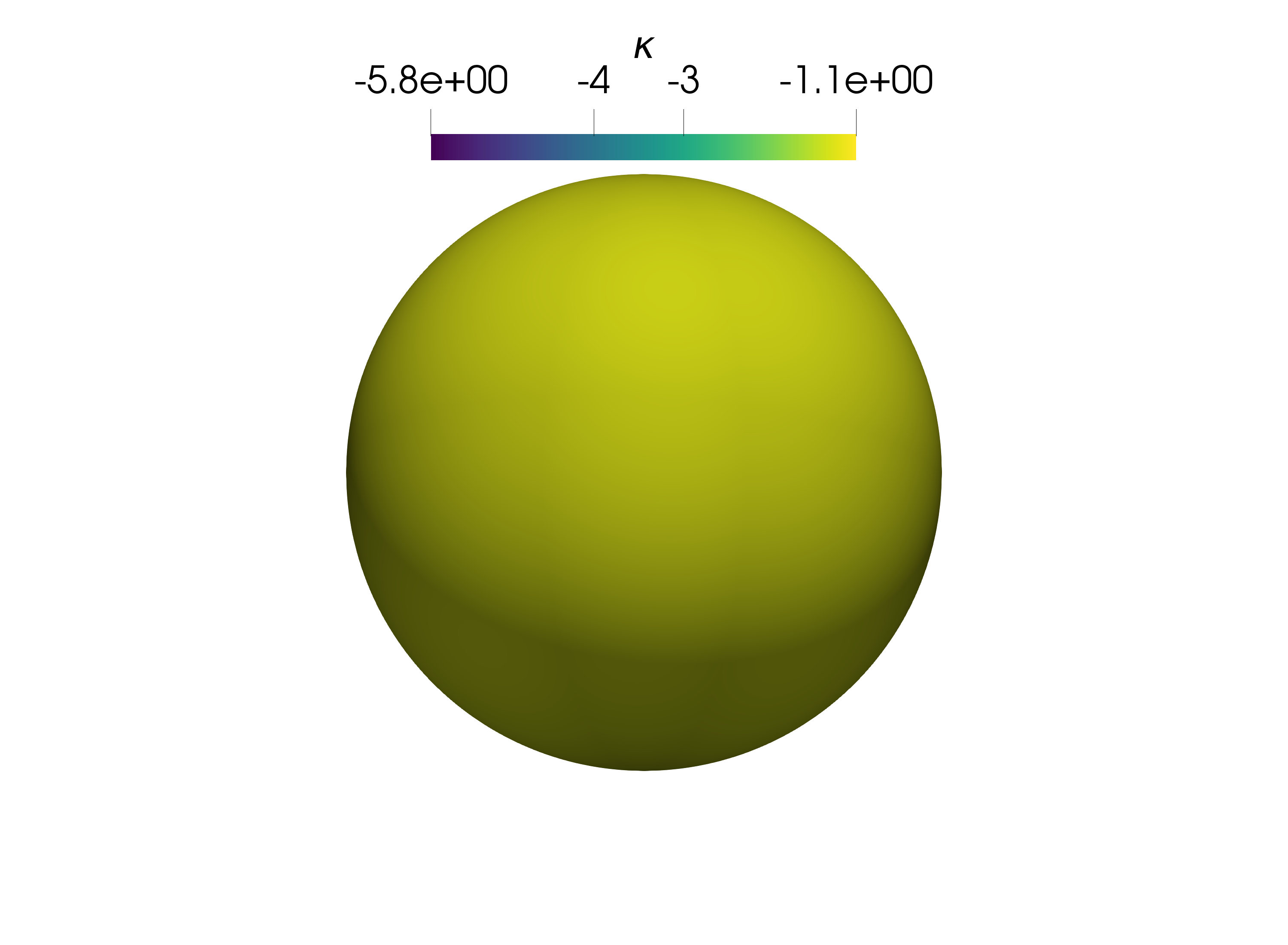}
            \caption*{\(t = 1.5\)}
        \end{subfigure}
        \caption{Surface diffusion}
        \label{fig:ellipsoid-surface-diffusion}
    \end{subfigure}
    \hfill
    \begin{subfigure}[c]{0.32\linewidth}
        \centering
        \includegraphics{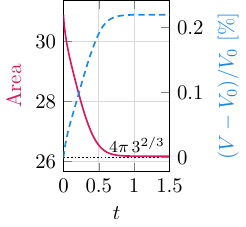}
        \caption{Area and volume change}
        \label{fig:ellipsoid-surface-diffusion-area-volume}
    \end{subfigure}

    \medskip
    \kappacolorbar{-5.8}{-1.1}{-5,-4,-3,-2}
    \caption{Relaxation of the ellipsoid under the three flows at selected times, with the energy (Willmore flow without and with spontaneous curvature) and the area and relative volume change (surface diffusion).}
    \label{fig:ellipsoid-shapes}
\end{figure}

We start all three flows from the same ellipsoid,
\begin{align}
    \Gamma(0) = \bigl\{ \bx \in \mathbb{R}^3 : (x_1/3)^2 + x_2^2 + x_3^2 = 1 \bigr\}. 
\end{align}
The parameters for each flow are given in \cref{tab:parameters-3d}.
We expect Willmore flow to relax to a sphere with energy \(8\pi\),
Willmore flow with spontaneous curvature to a sphere of radius
\(2/\abs{\kappa_0}=2\), and surface diffusion to a sphere with the
same volume as the initial ellipsoid. \Cref{fig:ellipsoid-shapes}
shows snapshots of the shapes at different times. We observe that all
three flows relax toward the expected shape and energy. Since the
limiting sphere of Willmore flow with spontaneous curvature has
\(\kappa = \kappa_0\), the Helfrich energy~\cref{eq:helfrich-energy}
tends to zero. For surface diffusion, we observe a slight volume gain
of \(0.22\%\). 

\subsection{Willmore flow of a torus}
\label{sec:exp-torus}
\begin{figure}[ht]
    \centering
    \begin{subfigure}{0.66\linewidth}
        \centering
        \begin{subfigure}{0.32\linewidth}
            \centering
            \includegraphics[width=\linewidth, trim=273 126 265 368, clip]{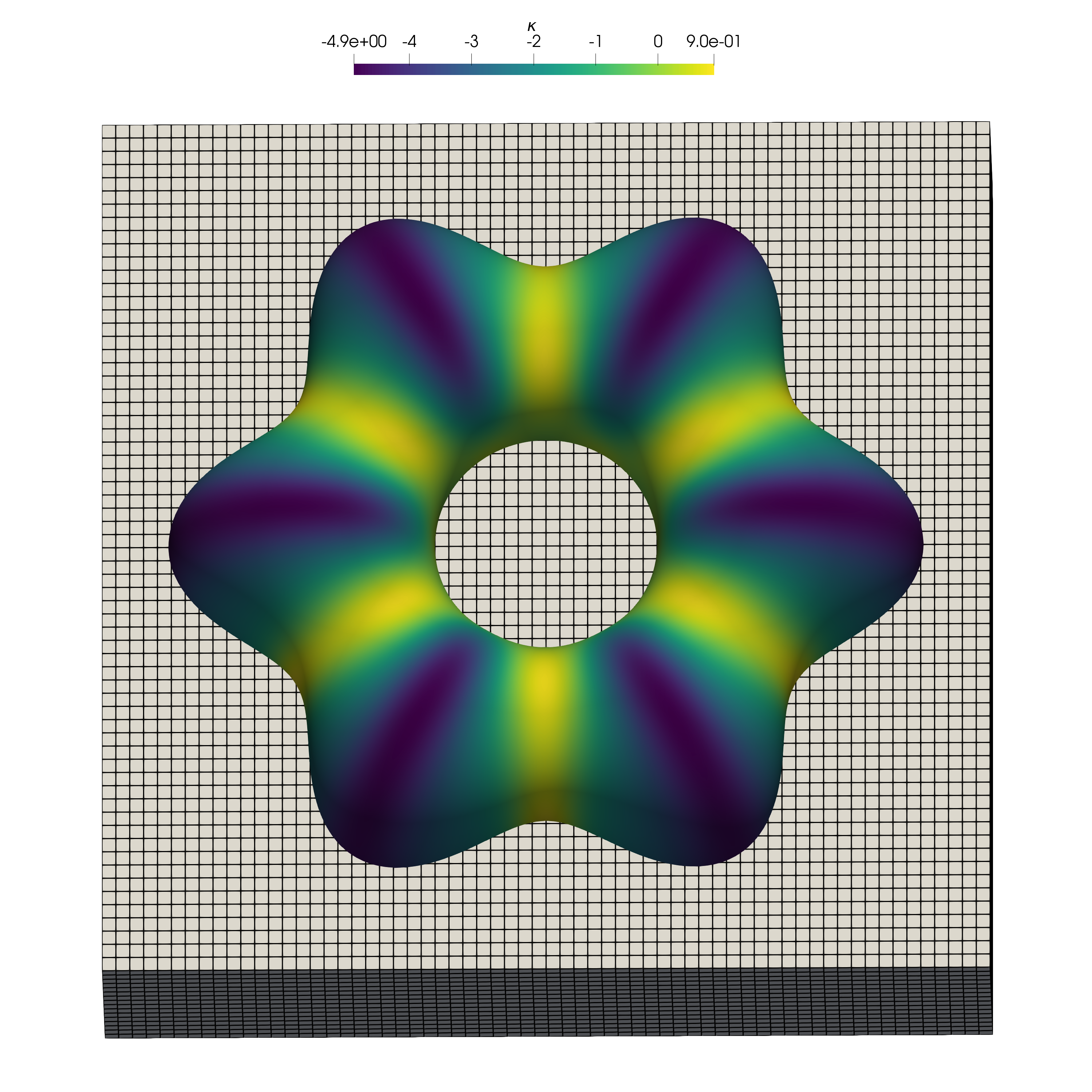}
            \caption*{\(t = 0\)}
        \end{subfigure}\hfill
        \begin{subfigure}{0.32\linewidth}
            \centering
            \includegraphics[width=\linewidth, trim=273 126 265 368, clip]{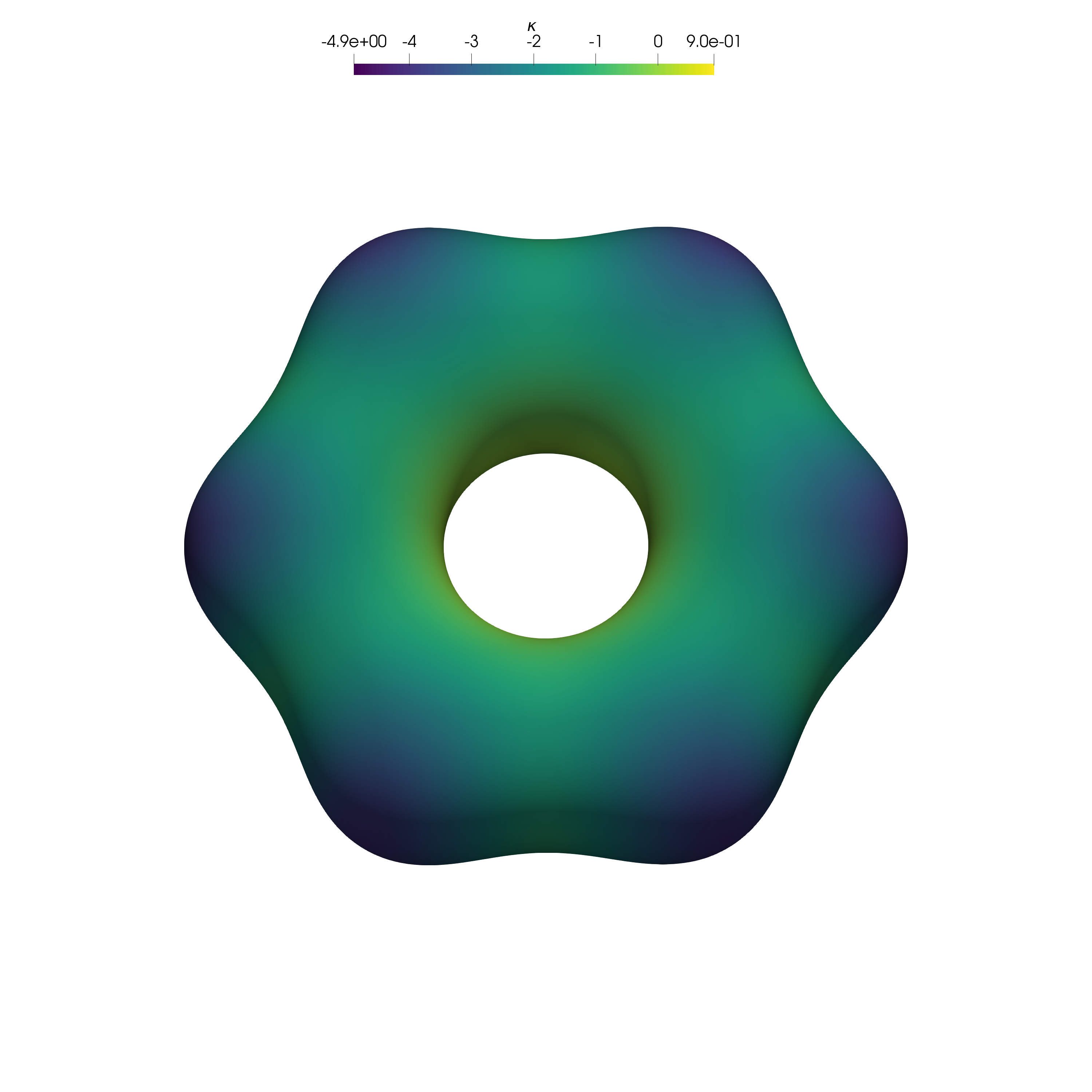}
            \caption*{\(t = 0.003\)}
        \end{subfigure}\hfill
        \begin{subfigure}{0.32\linewidth}
            \centering
            \includegraphics[width=\linewidth, trim=273 126 265 368, clip]{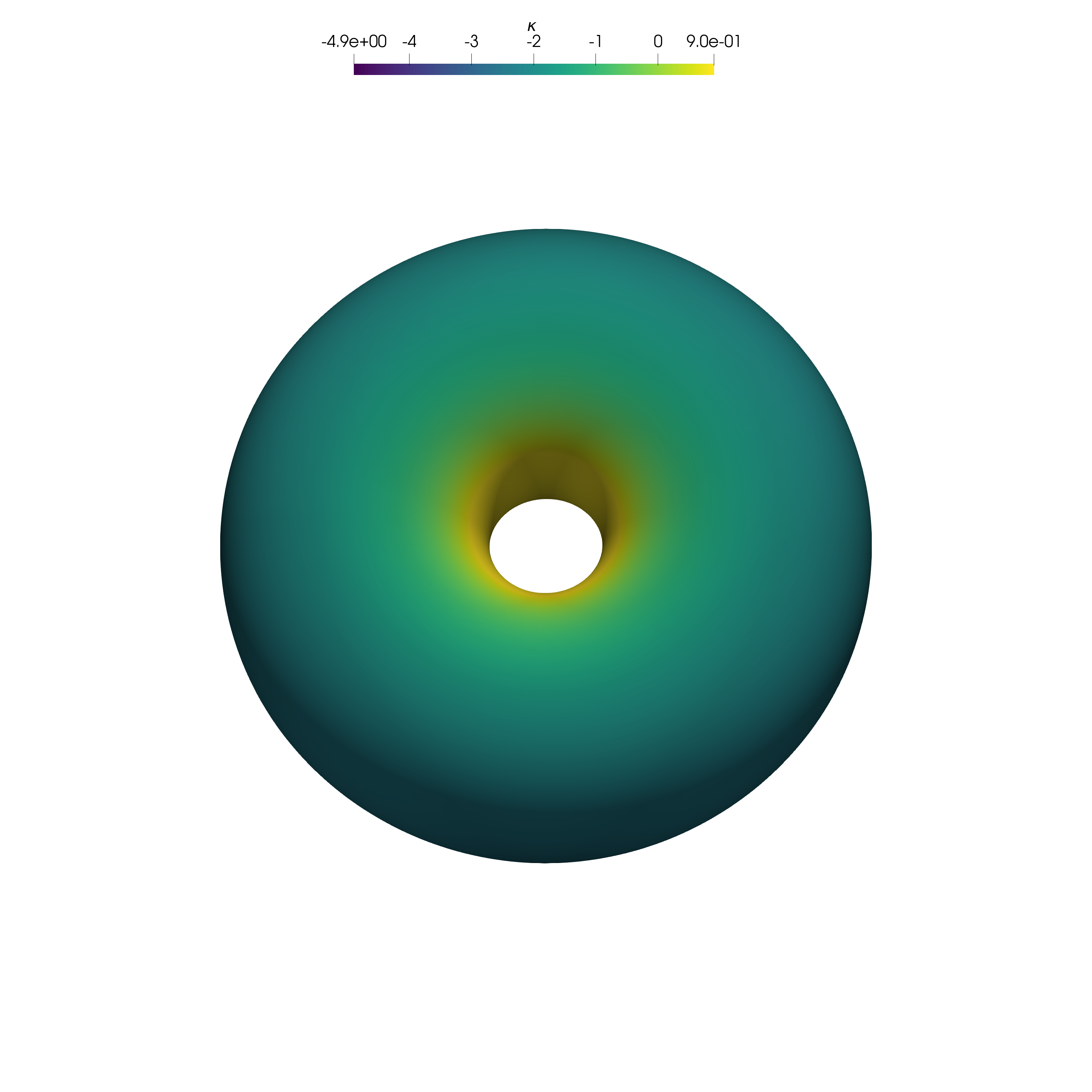}
            \caption*{\(t = 0.400\)}
        \end{subfigure}

        \smallskip
        \kappacolorbar[0.75\linewidth]{-4.9}{0.9}{-4,-3,-2,-1,0}
        \caption{Surface at selected times}
        \label{fig:torus-snapshots}
    \end{subfigure}
    \hfill
    \begin{subfigure}{0.32\linewidth}
        \centering
        \includegraphics{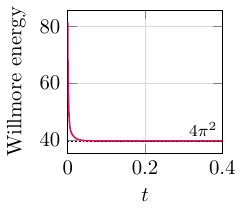}
        \caption{Energy}
        \label{fig:torus-energy}
    \end{subfigure}
    \caption{Willmore flow of a torus. At \(t = 0\) the background mesh \(\widetilde{\cT}_h\) is shown behind the surface. 
    }
    \label{fig:torus}
\end{figure}

Next, the initial surface is a torus with core radius \(1\) and a perturbed tube radius, given by 
\begin{equation}
    \phi^0(x, y, z) = \sqrt{(\varrho - 1)^2 + z^2} - r(\theta, \eta),
    \qquad
    r(\theta, \eta) = \frac{1}{2} \Bigl( 1 + 0.4 \cos(6\theta)\, \frac{1 + \cos\eta}{2} \Bigr),
\end{equation}
where \(\varrho = \sqrt{x^2 + y^2}\), \(\theta = \operatorname{atan2}(y, x)\), and \(\eta = \operatorname{atan2}(z, \varrho - 1)\). The torus is expected to relax to the Clifford torus, whose ratio of core radius to tube radius is \(\sqrt{2}\), and whose energy is \(E = 4\pi^2 \approx 39.48\). \Cref{fig:torus} shows snapshots of the evolution, together with the energy. We observe that the torus relaxes toward the Clifford torus. The energy decreases monotonically and flattens out toward the expected value, and at the final time \(T = 0.4\) it is \(39.63\).  

\subsection{Pearling of capsules under Willmore flow with spontaneous curvature}
\begin{figure}[ht]
    \centering
    \begin{subfigure}{\linewidth}
        \centering
        \includegraphics[width=0.24\linewidth, trim=226 383 226 383, clip]{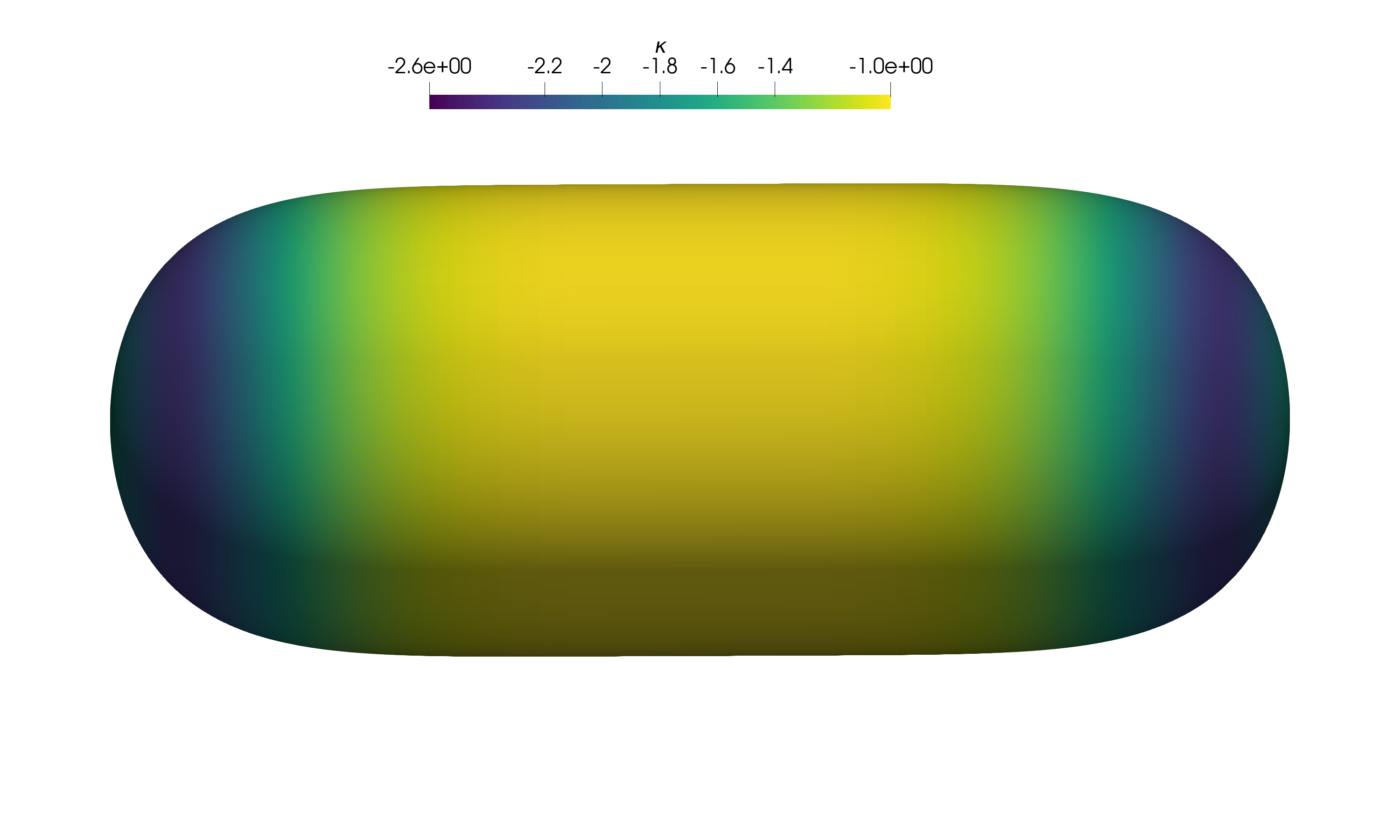}\hfill
        \includegraphics[width=0.24\linewidth, trim=226 383 226 383, clip]{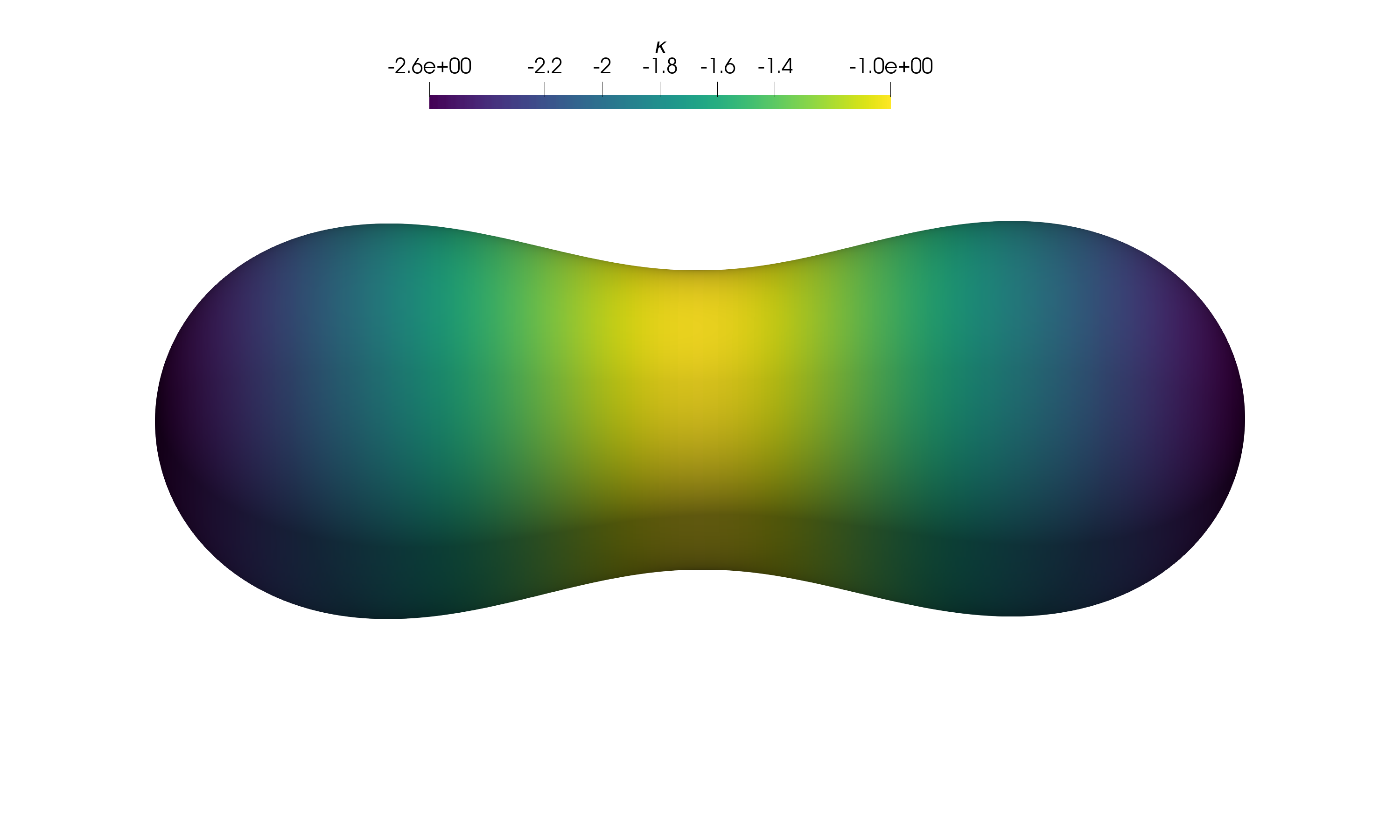}\hfill
        \includegraphics[width=0.24\linewidth, trim=226 383 226 383, clip]{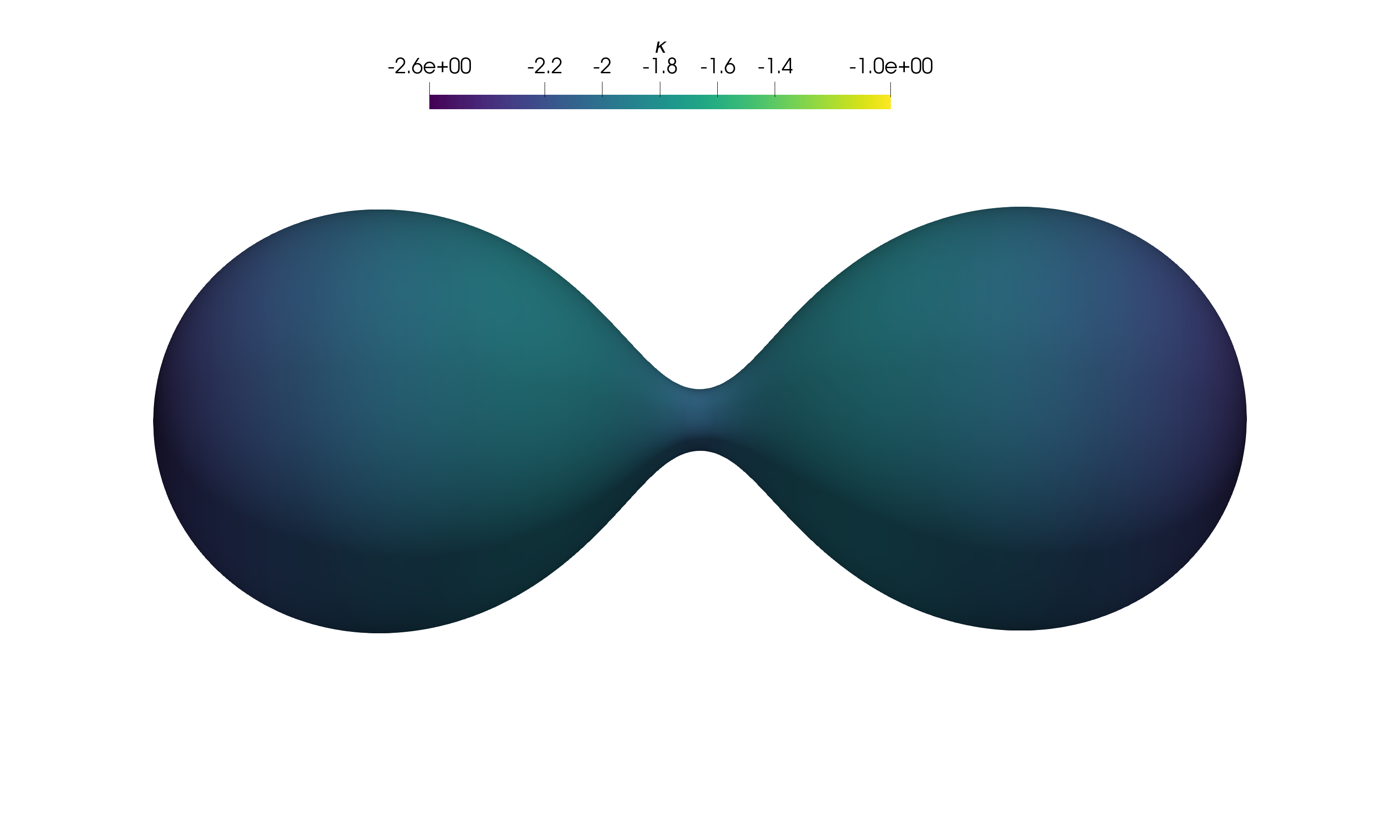}\hfill
        \includegraphics[width=0.24\linewidth, trim=226 383 226 383, clip]{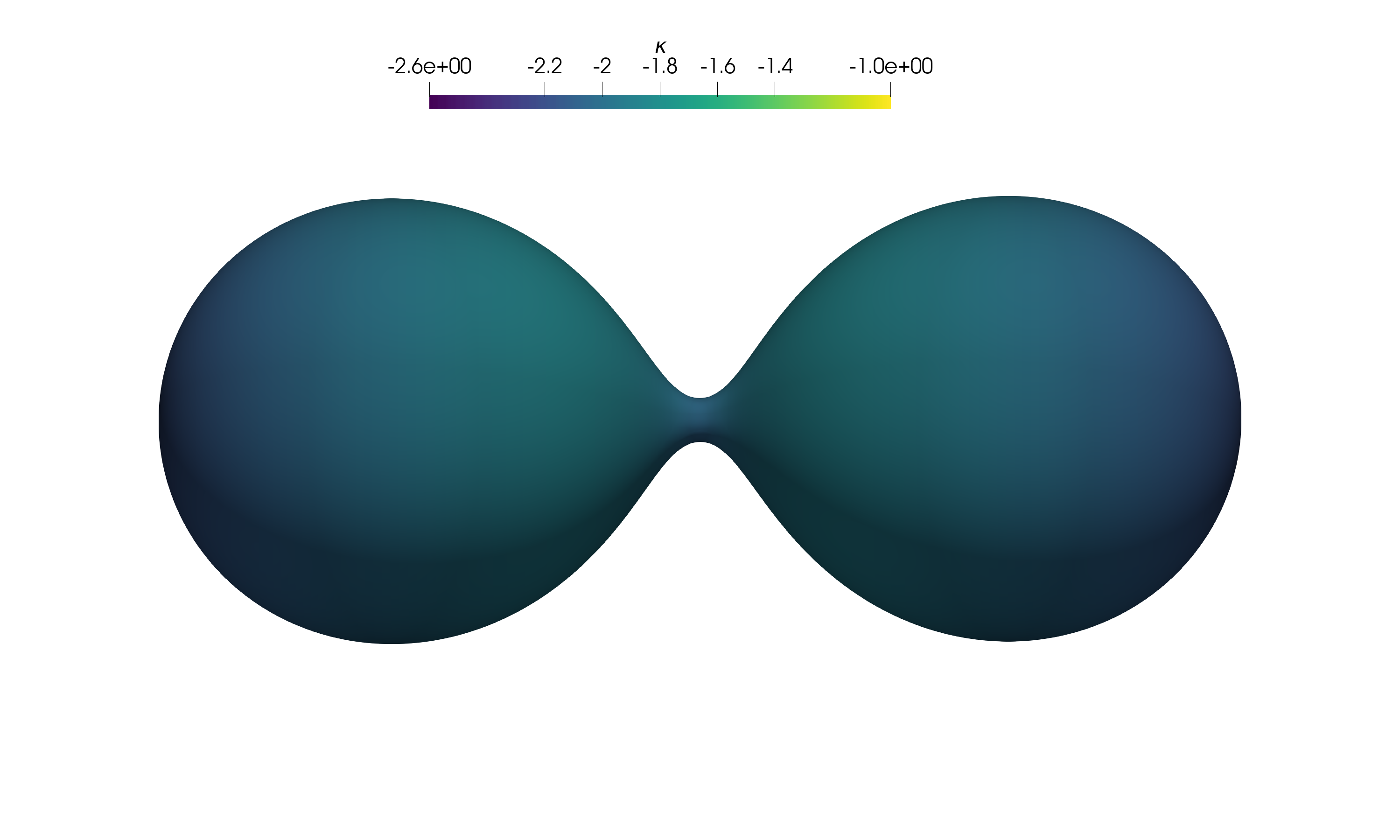}

        {\footnotesize
        \makebox[0.24\linewidth]{\(t = 0\)}\hfill
        \makebox[0.24\linewidth]{\(t = 0.300\)}\hfill
        \makebox[0.24\linewidth]{\(t = 0.652\)}\hfill
        \makebox[0.24\linewidth]{\(t = 1.002\)}\par}

        \smallskip
        \kappacolorbar{-2.6}{-1.0}{-2.6,-2.2,-1.8,-1.4,-1.0}
        \caption{Short capsule, \(\kappa_0 = -2\)}
        \label{fig:capsule-short}
    \end{subfigure}

    \medskip
    \begin{subfigure}{\linewidth}
        \centering
        \includegraphics[width=0.24\linewidth, trim=410 251 410 251, clip]{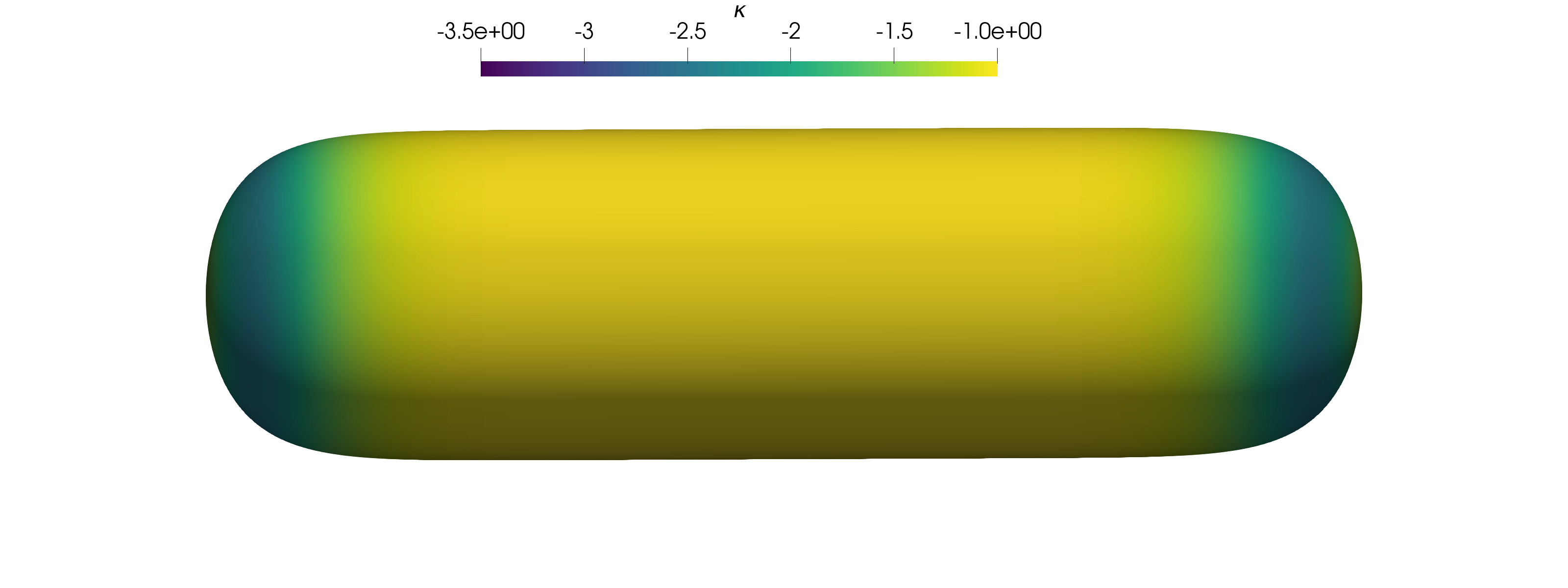}\hfill
        \includegraphics[width=0.24\linewidth, trim=410 251 410 251, clip]{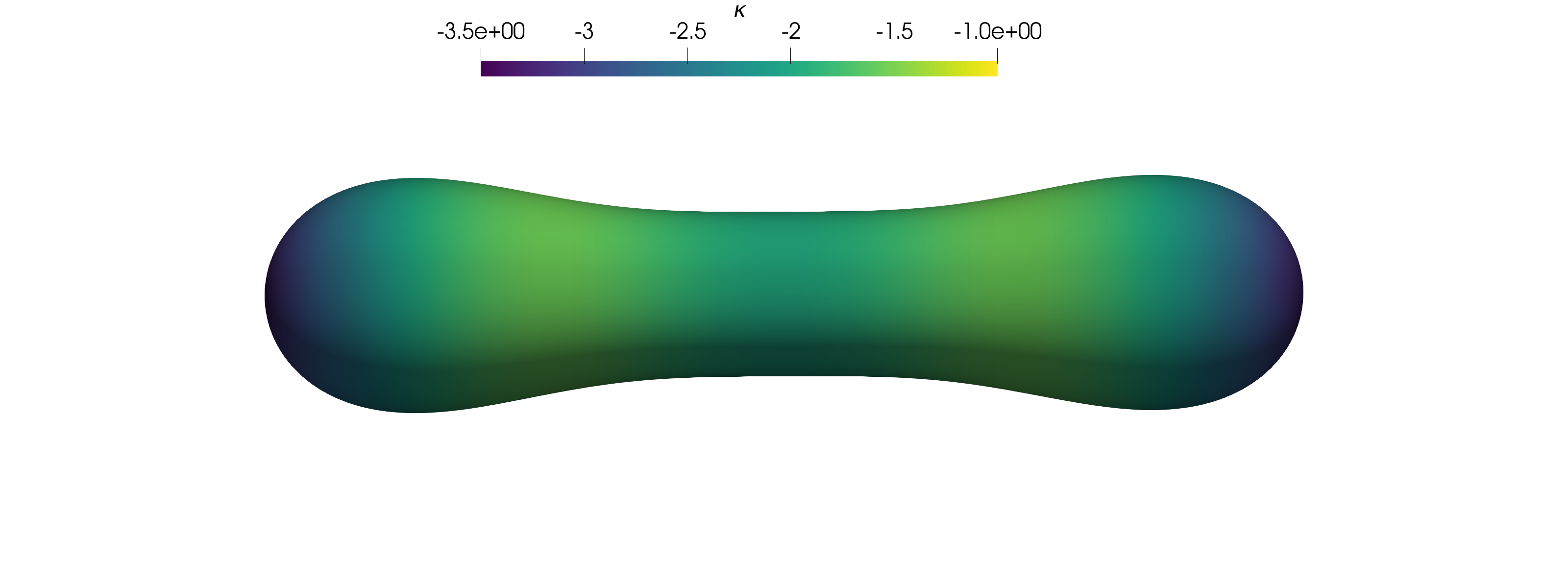}\hfill
        \includegraphics[width=0.24\linewidth, trim=410 251 410 251, clip]{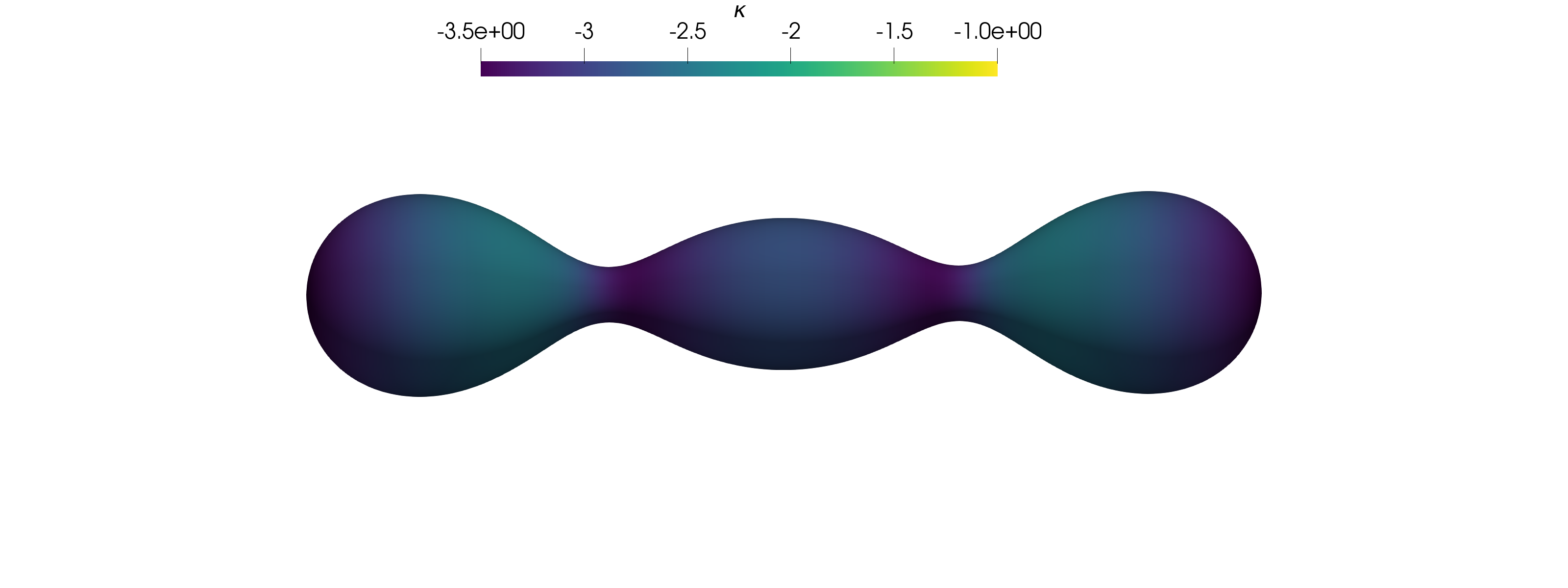}\hfill
        \includegraphics[width=0.24\linewidth, trim=410 251 410 251, clip]{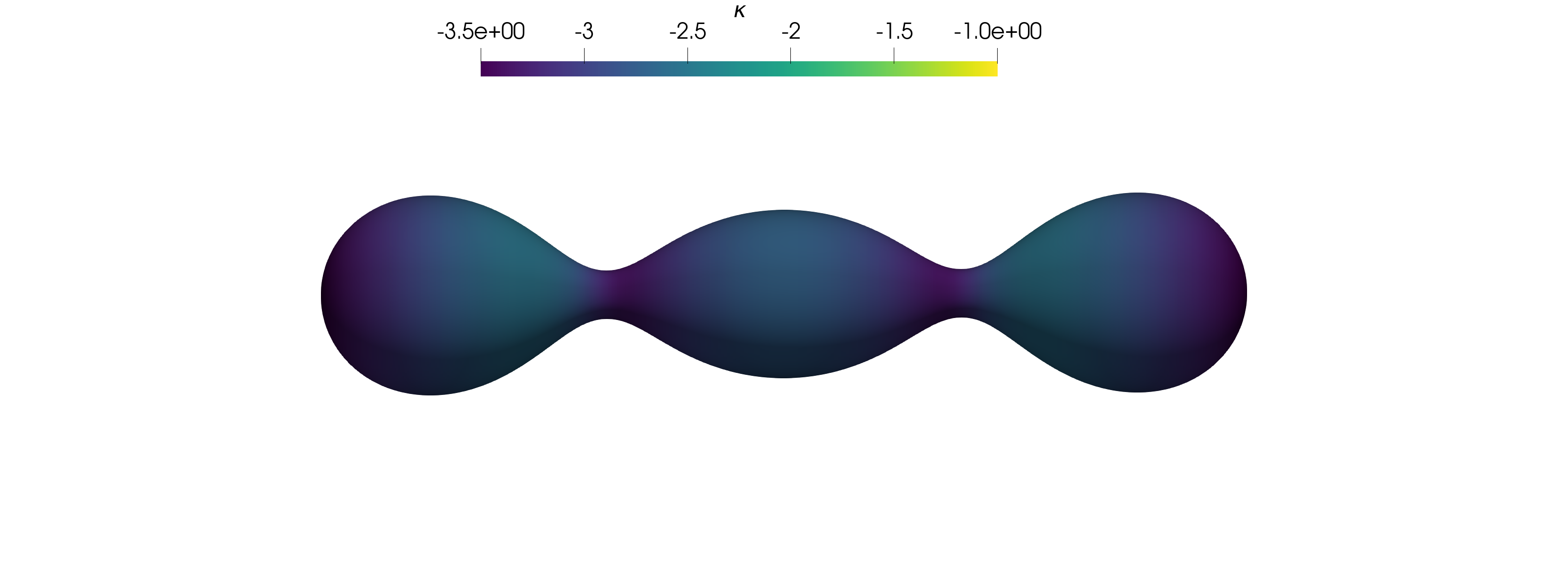}

        {\footnotesize
        \makebox[0.24\linewidth]{\(t = 0\)}\hfill
        \makebox[0.24\linewidth]{\(t = 0.101\)}\hfill
        \makebox[0.24\linewidth]{\(t = 0.204\)}\hfill
        \makebox[0.24\linewidth]{\(t = 0.299\)}\par}

        \smallskip
        \kappacolorbar{-3.5}{-1.0}{-3.5,-3.0,-2.5,-2.0,-1.5,-1.0}
        \caption{Long capsule, \(\kappa_0 = -3\)}
        \label{fig:capsule-long}
    \end{subfigure}
    \caption{Pearling of the capsules under Willmore flow with spontaneous curvature at selected times.}
    \label{fig:capsule-shapes}
\end{figure}

\begin{figure}[ht]
    \centering
    \begin{subfigure}{0.48\linewidth}
        \centering
        \includegraphics[width=\linewidth]{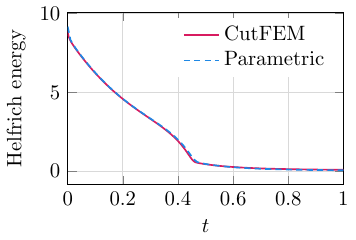}
        \caption{Short capsule}
        \label{fig:capsule-energy-short}
    \end{subfigure}
    \hfill
    \begin{subfigure}{0.48\linewidth}
        \centering
        \includegraphics[width=\linewidth]{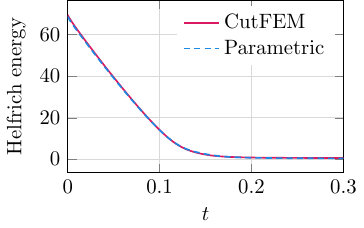}
        \caption{Long capsule}
        \label{fig:capsule-energy-long}
    \end{subfigure}
    \caption{Energy for the capsules under Willmore flow with spontaneous curvature, compared with \cite{ContriFrancisMassingEtAl2026}.}
    \label{fig:capsule-energy}
\end{figure}

We consider two experiments in which Willmore flow with spontaneous curvature leads to pearling, similar to the tests in \cite{ContriFrancisMassingEtAl2026,GarckeNurnbergZhao2026}. The geometries are smooth approximations of the capsules in~\cite{ContriFrancisMassingEtAl2026}. 
The short and the long capsules are given by
\begin{align}
    (x_1/2.5)^6 + x_2^2 + x_3^2 = 1
    \qquad \text{and} \qquad
    (x_1/3.5)^{10} + x_2^2 + x_3^2 = 1.
\end{align}
\Cref{fig:capsule-shapes,fig:capsule-energy} show the shapes at selected times and the energy, together with data from the parametric finite element method in~\cite{ContriFrancisMassingEtAl2026}.
The energy evolution of our method closely matches theirs. 

\newpage
\subsection{Pinch-off under surface diffusion}
\label{subsection:pinch-off}
\begin{figure}[ht]
    \centering
    \begin{subfigure}{0.49\linewidth}
        \centering
        \includegraphics[width=\linewidth, trim=93 287 93 287, clip]{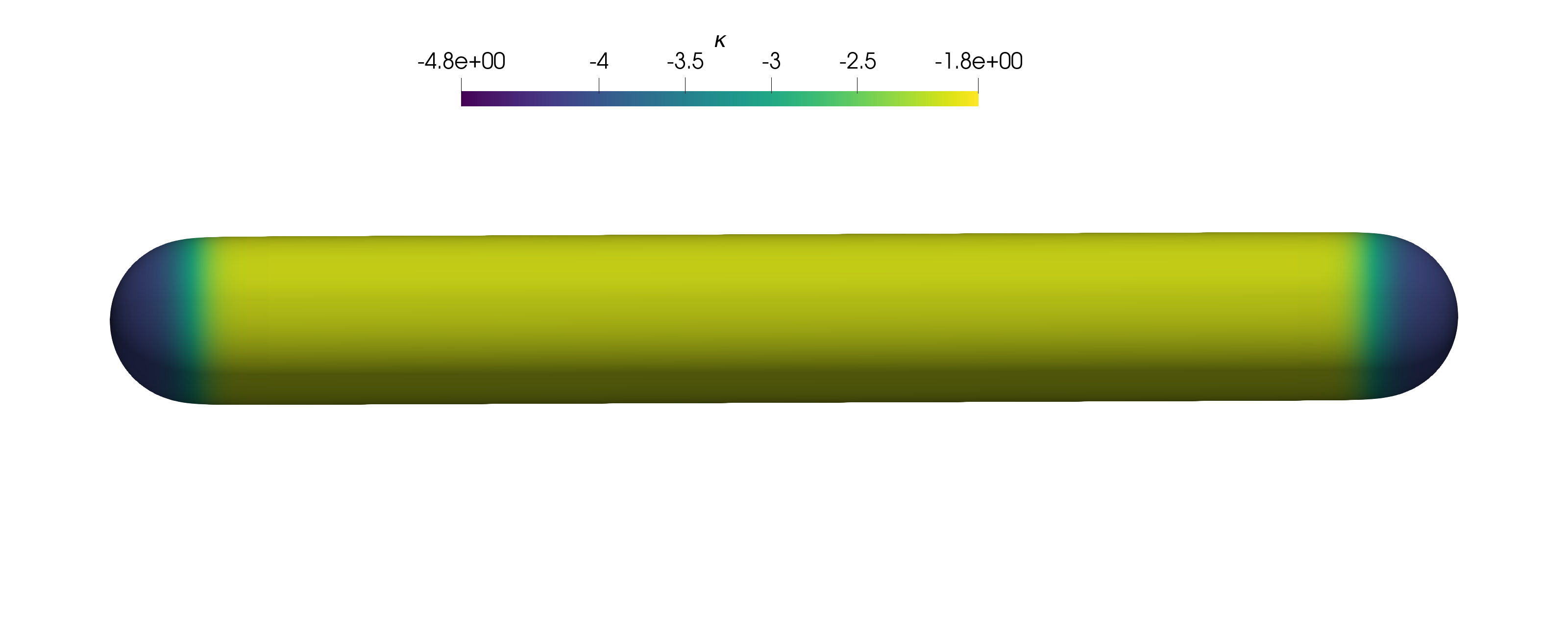}
        \caption{\(t = 0\)}
    \end{subfigure}\hfill
    \begin{subfigure}{0.49\linewidth}
        \centering
        \includegraphics[width=\linewidth, trim=93 287 93 287, clip]{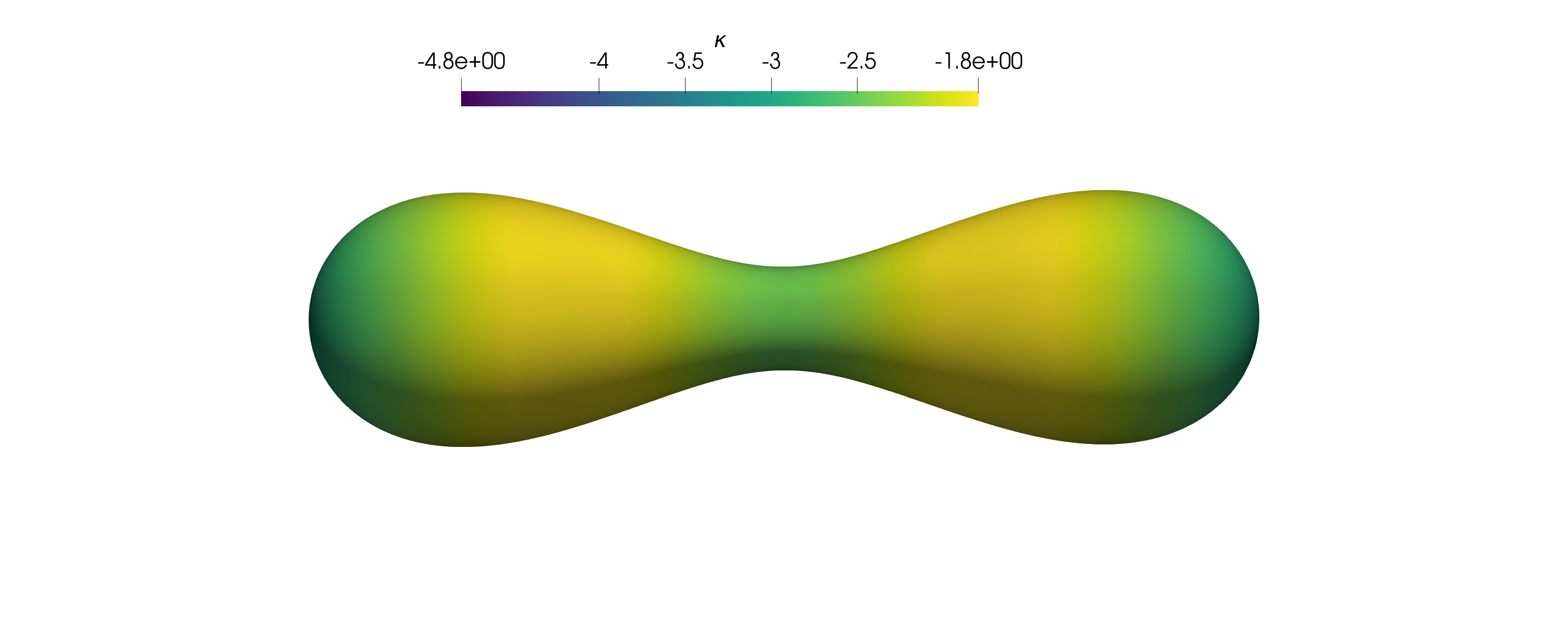}
        \caption{\(t = 0.21234\)}
    \end{subfigure}

    \medskip
    \begin{subfigure}{0.49\linewidth}
        \centering
        \includegraphics[width=\linewidth, trim=93 287 93 287, clip]{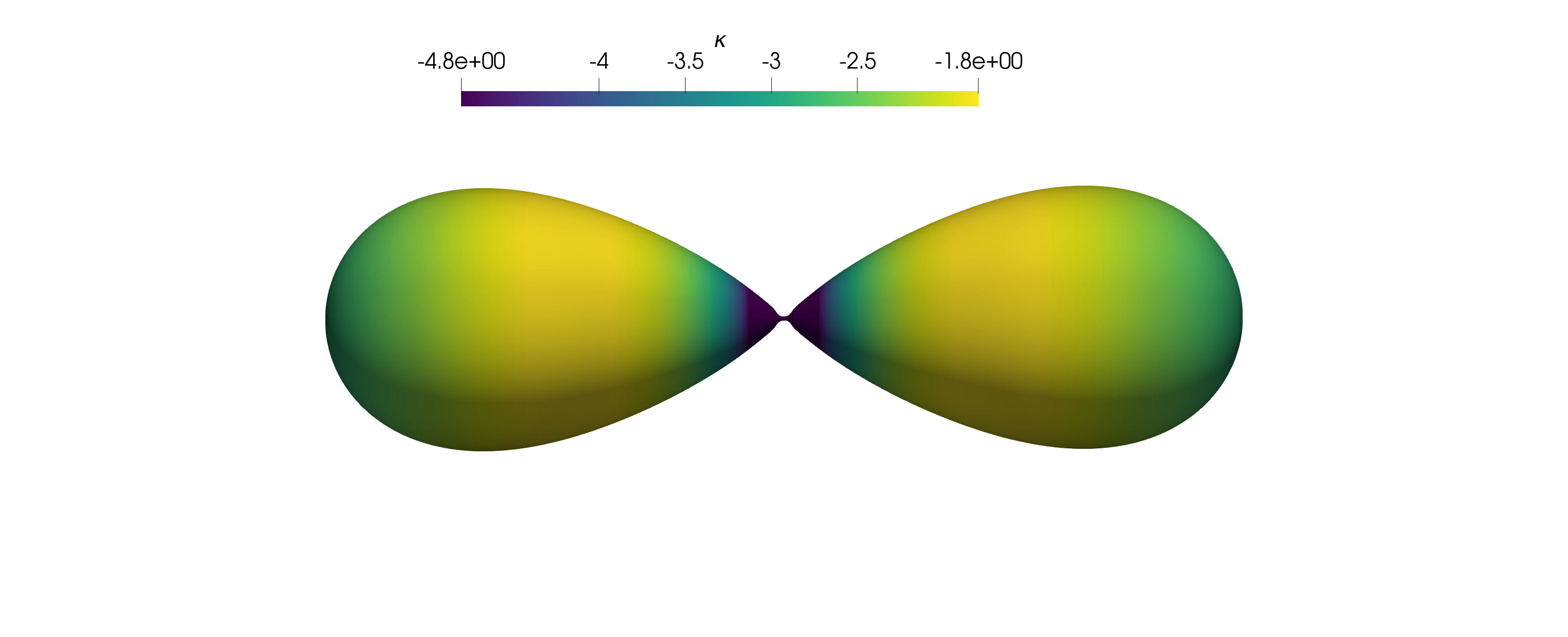}
        \caption{\(t = 0.24271\)}
    \end{subfigure}\hfill
    \begin{subfigure}{0.49\linewidth}
        \centering
        \includegraphics[width=\linewidth, trim=93 287 93 287, clip]{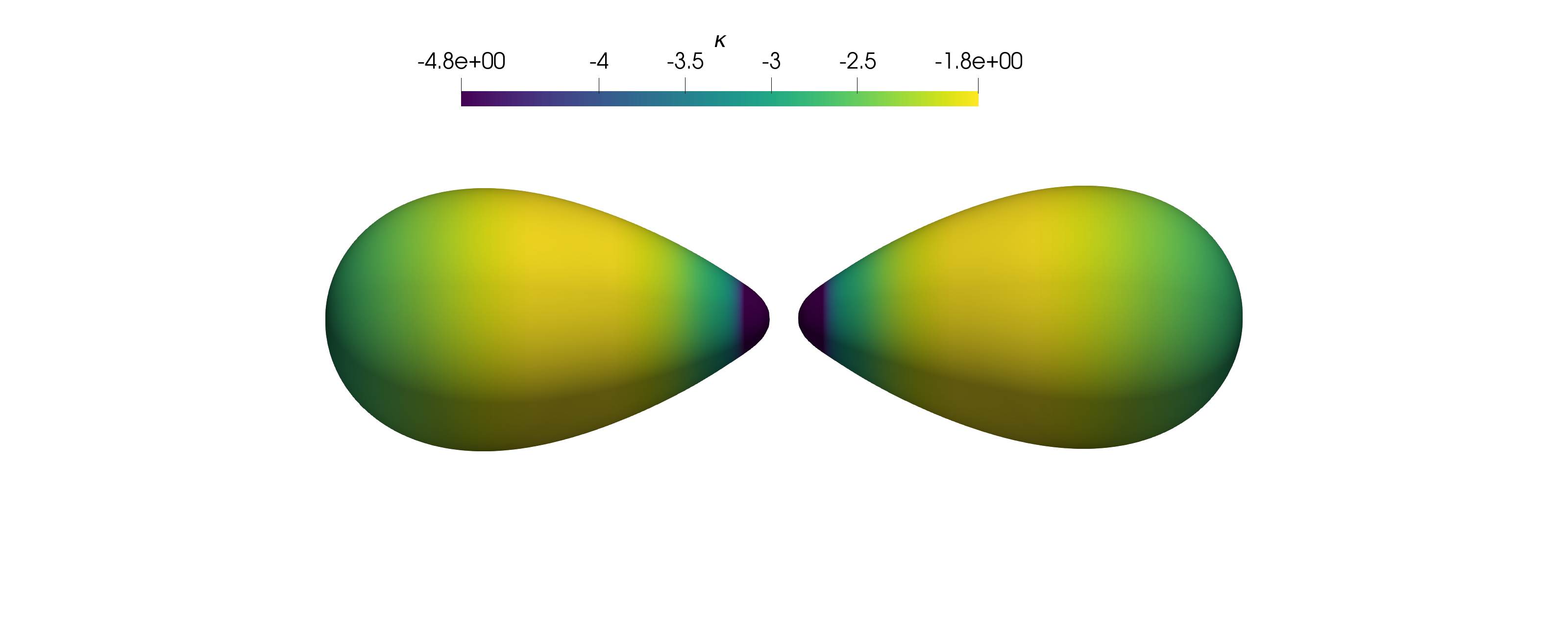}
        \caption{\(t = 0.24274\)}
    \end{subfigure}

    \medskip
    \begin{subfigure}{0.49\linewidth}
        \centering
        \includegraphics[width=\linewidth, trim=93 287 93 287, clip]{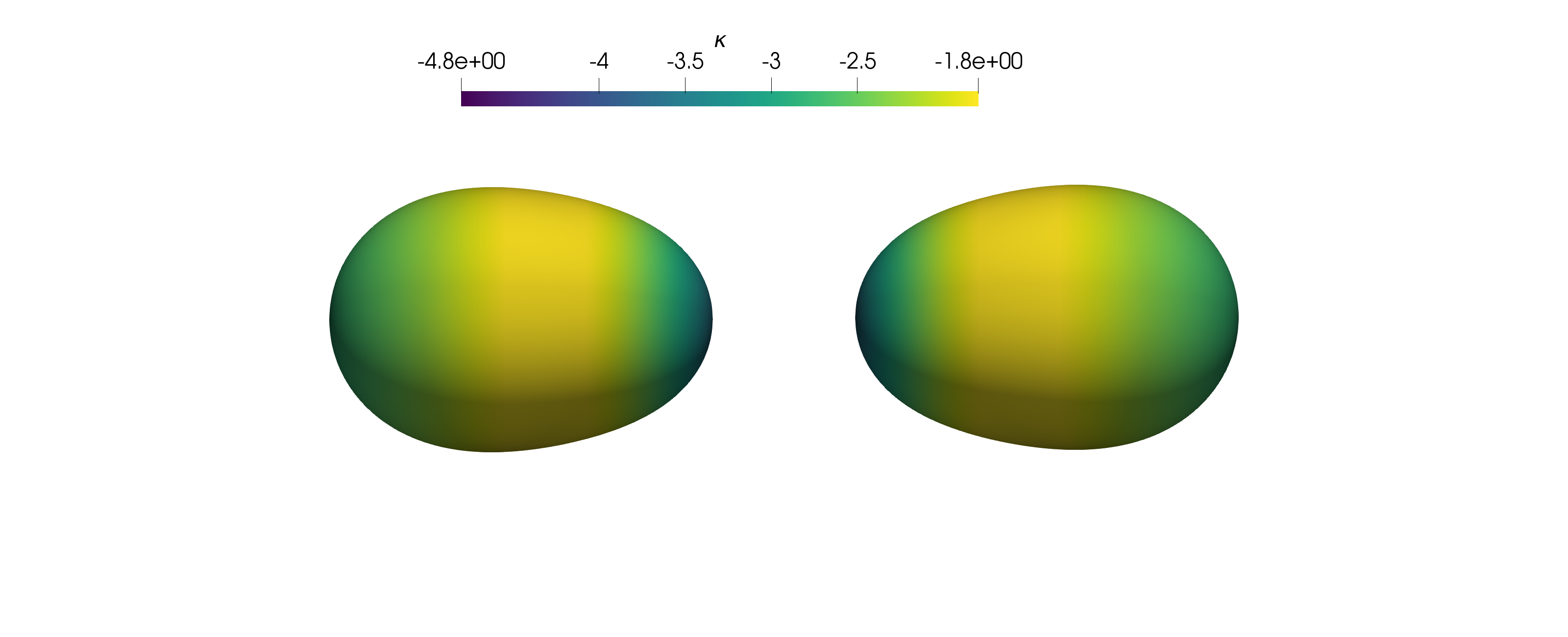}
        \caption{\(t = 0.25220\)}
    \end{subfigure}\hfill
    \begin{subfigure}{0.49\linewidth}
        \centering
        \includegraphics[width=\linewidth, trim=93 287 93 287, clip]{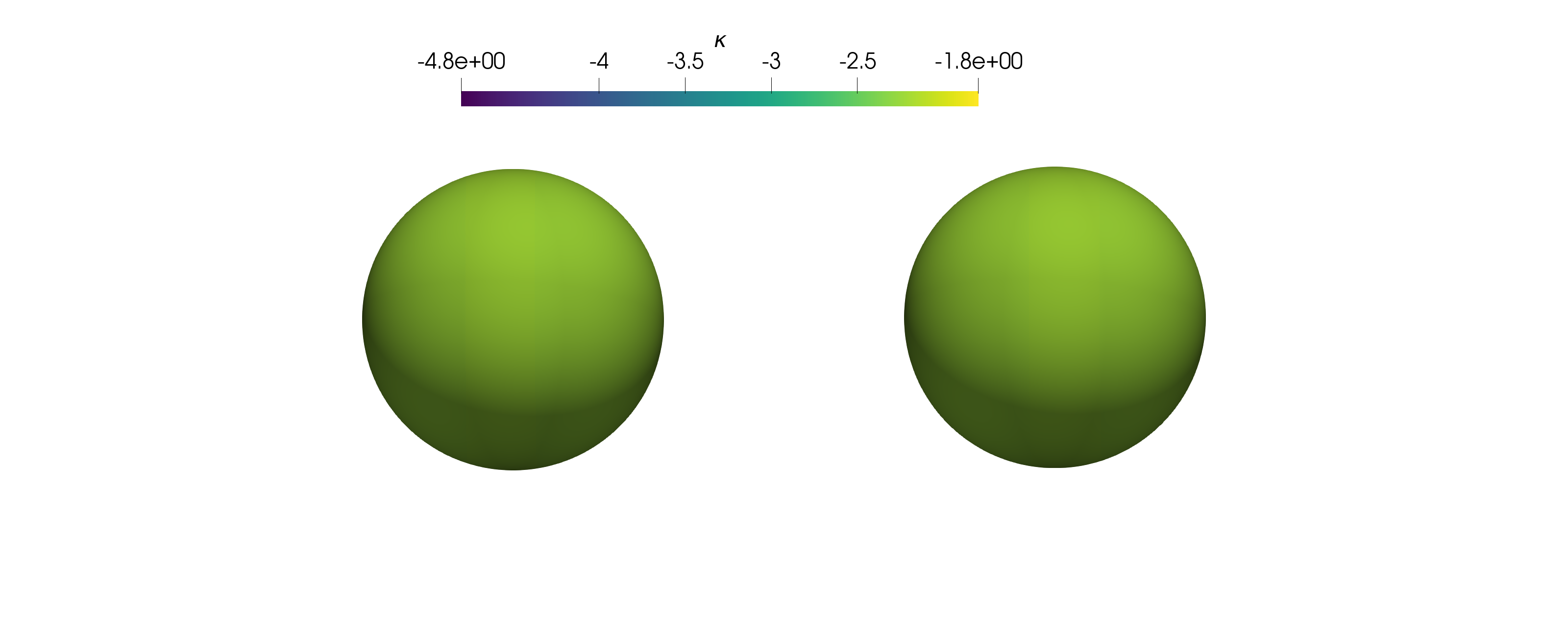}
        \caption{\(t = 0.39992\)}
    \end{subfigure}

    \medskip
    \kappacolorbar{-4.8}{-1.8}{-4.8,-4.2,-3.6,-3.0,-2.4,-1.8}
    \caption{Pinch-off of the rod under surface diffusion. The color scale is clipped at \(\kappa = -4.8\); values below are shown in the darkest color. The minimum of \(\kappa_h\) is \(-88\) in (c) and \(-11.8\) in (d).}
    \label{fig:pinch-off-shapes}
\end{figure}

The last experiment is surface diffusion of a long rod, which leads to a pinch-off.
The rod has length \(8\) and radius \(1/2\), and is given by
\begin{equation}
    \phi^0(x, y, z) = \sqrt{y^2 + z^2 + g(x)^2} - \tfrac{1}{2},
    \qquad
    g(x) = m(x - 3.52) + m(-x - 3.52),
\end{equation}
where \(m(s) = \frac{1}{2}\bigl(s + \sqrt{s^2 + 0.04}\bigr)\) is a smooth approximation of \(\max(s, 0)\). The evolution is shown in \cref{fig:pinch-off-shapes}. The pinch-off occurs at \(t \approx 0.2427\). For comparison, \cite{BaoGarckeNurnberg2022} report a pinch-off at \(t \approx 0.2452\) for an \(8 \times 1 \times 1\) rod with a parametric method.

We detect the pinch-off by an increase in the number of connected components of
\(\{\phi_h^n < 0\}\). In the time step after such an increase, the level set is reinitialized, and the curvature is reset in the next time step, as described in~\cref{sec:full-discrete-system}. Right after the pinch-off, the two tips have opposite normals, but are so close that their cut elements share degrees of freedom. We therefore solve~\cref{eq:discrete-curvature-vector} separately on each component.

As long as the tips are poorly resolved, the transported curvature soon becomes inaccurate again. We therefore repeat the reset after every reinitialization of the level set, that is, every fifth time step, until
\begin{equation}
    h \max_{\Gamma^n_h} |\kappa_h^{n+1}| \leqslant \tfrac{1}{2}
\end{equation}
holds in a time step with reinitialization. In this experiment, the curvature is reset eight times.

\begin{figure}[ht]
    \centering
    \includegraphics[width=0.7\linewidth]{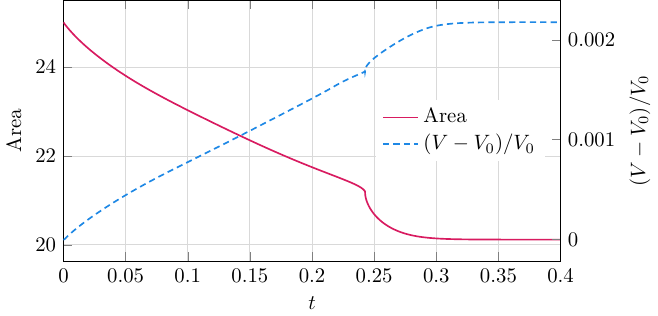}
    \caption{Area (left axis) and relative volume change (right axis) for the pinch-off under surface diffusion. The pinch-off occurs at \(t = 0.24271\).}
    \label{fig:pinch-off-area-volume}
\end{figure}

After the pinch-off, the two parts relax to two spheres, and right after the pinch-off, the velocity at the new tips is high.
\Cref{fig:pinch-off-area-volume} shows the area and the relative volume change. The area decreases and drops sharply at the pinch-off, and at the final time the volume has increased by \(0.22\%\).

\section{Conclusion and outlook}
\label{sec:conclusions}

We have presented a cut finite element method for surface diffusion
and for Willmore flow with and without spontaneous curvature. To the
best of our knowledge, it is the first CutFEM developed for
fourth-order geometric curvature flows.  The method is relatively
simple to implement as it involves only three scalar unknowns: the
mean curvature, the normal velocity, and the level set function, all of
which are discretized with continuous, piecewise quadratic finite
elements on a fixed background mesh.  In each time step, the curvature
and the velocity are obtained from one linear system, and the level
set function from another.  As no explicit surface mesh is needed,
topological transitions can be handled seamlessly and do not require
any mesh surgery, only a reset of the curvature.

The numerical experiments demonstrate the performance of our method
for both flows.  For a circle under Willmore flow, we observed
first-order convergence of the radius and the curvature.  In three
dimensions, the ellipsoids relaxed to the expected spheres for each
flow, and the perturbed torus approached the Clifford torus, with a
final energy close to the theoretical value \(4\pi^2\).  The energy of
the pearling capsules and the pinch-off time of the rod closely agree
with the results of parametric methods
in~\cite{ContriFrancisMassingEtAl2026}
and~\cite{BaoGarckeNurnberg2022}, respectively.  The computations also
reproduce the decay expected from the gradient flow structure, that
is, of the bending energy under Willmore flow and of the surface area
under surface diffusion, while the enclosed volume  changes only
marginally for the latter.

Several questions remain open. A theoretical analysis of the stability
and convergence properties of the method is missing.
The time discretization is based on backward differences of first order, and an extension to higher-order
BDF schemes seems natural, similar to their  
use in parametric approaches~\cite{KovacsLiLubich2021,HuLi2022}.
Our current treatment of topological changes is tailored to the pinch-off
considered here, and more general and robust algorithms for detecting such
changes and resetting the curvature are left for future work.
Adaptive mesh refinement would help to
better resolve thin necks, which are only a few elements wide in our computations.
Another interesting extension is to include additional constraints, such as the conservation of area and
volume in Helfrich flow. 
Finally, the surface evolution can be coupled to equations in the bulk on the same
background mesh, for instance to a surrounding fluid to simulate the dynamics of vesicles.
We have partially addressed these last three directions in parallel
work~\cite{BerreNeivaMassing2026}, where we combine adaptive mesh
refinement with a two-phase flow model for locally inextensible
vesicles.

\section*{Acknowledgments}
The authors thank Alessandro Contri for fruitful discussions on the simulation of geometric curvature flows and for
sharing the data from~\cite{ContriFrancisMassingEtAl2026}.

\section*{Disclosure on AI Use}
During this work the authors used Claude Code (Anthropic), an AI assistant. Starting from simulation code originally written by the authors, Claude Code was used to implement new functionality and to restructure the code, as well as to debug and build small diagnostic tests.
In preparing the manuscript, Claude was also used to draft and revise
parts of the introduction and conclusions, and to proofread the
language and the mathematical presentation throughout the paper. The
authors reviewed and revised all suggested changes.
The authors made all choices about the numerical method, its discretization and stabilization, the experiments, the parameters, and how results are interpreted.
Every reported result comes from simulations the authors ran and checked themselves, and the authors are responsible for the simulation code used to produce them. The authors assume responsibility for all content.

\bibliographystyle{siamplain}
\bibliography{references}

\end{document}